\documentclass[12pt,reqno]{amsart}

\usepackage{amsmath,amssymb,amsthm}
\usepackage{amsthm, amsfonts, mathrsfs}
\usepackage{mathptmx}
\usepackage{fullpage}
\usepackage{amsfonts,graphicx}
\usepackage{ragged2e}
\usepackage{multicol}
\usepackage{fullpage}
\usepackage{amsfonts,graphicx}
\usepackage{xcolor} 
\usepackage[colorlinks=true,
            linkcolor=blue,
            citecolor=blue,
            urlcolor=blue]{hyperref}
\newcommand{\rev}[1]{#1}
\makeatletter

\newcommand{\Rmnum}[1]{\expandafter\@slowromancap\romannumeral #1@}
\makeatother

\newtheorem{thm}{Theorem}[section]

\newtheorem{definition}{Definition}[section]

\newtheorem{lemma}[thm]{Lemma}
\newtheorem{remark}{Remark}[section]
\newtheorem{theorem}[thm]{Theorem}
\newtheorem{proposition}[thm]{Proposition}

\usepackage[numbers,sort&compress]{natbib}

\allowdisplaybreaks[4]

\begin{document}

\author{Songzhuang Chen}
\address{School of Mathematics and Statistics, Anhui Normal University, Wuhu, 241002,
China} \email{csz0928@outlook.com}

\author{Hongyun Peng}
\address{School of Mathematics and Statistics, Guangdong University of Technology, Guangzhou, 510520, China} \email{penghy010@163.com}

\title[Optimal decay for a chemotaxis system]{Optimal $L^r$ Decay Rates for
Weak Solutions of the 3D Hyperbolic--Parabolic Keller--Segel System with
Discontinuous Initial Data}

\begin{abstract}
In this paper, we establish the optimal time decay rates for global weak
solutions to the three-dimensional Cauchy problem for a
hyperbolic-parabolic Keller--Segel system with discontinuous initial data.
Specifically, we prove that $\|(u-u_\infty)(t)\|_{L^r}$
$(2\leq r\leq\infty)$ and $\|\mathbf v(t)\|_{L^p}$
$(2\leq p\leq p_0,\ 4<p_0<6)$ decay at the rates $(1+t)^{-\beta_r}$ and
$(1+t)^{-\beta_p}$, respectively, where $\beta_q:=2-\frac{5}{2q}$. 
These rates are optimal under a Fourier non-degeneracy condition on the
initial data. For $q>2$ the decay is faster than that of the
heat kernel, since the diffusion wave structure of the system. We also obtain the
optimal first-order $L^2$ decay rate $(1+t)^{-5/4}$ for $\nabla u$,
$\partial_t\mathbf v$ and the low-frequency part of $\nabla\mathbf v$, and
show that the flow does not smooth the hyperbolic component $\mathbf v$. These results extend the decay theory of the logarithmically sensitive
Keller--Segel system from strong solutions in the $L^2$ framework to weak
solutions with discontinuous initial data.
\end{abstract}

\makeatletter
\def\@subjclass@version{2020}
\def\@subjclasstext{2020 Mathematics Subject Classification}
\makeatother


\maketitle
\numberwithin{equation}{section}
\bigbreak
\section{Introduction}
Chemotaxis, the directed migration of cells or organisms in response to spatial gradients of chemical signals, is a fundamental biological mechanism governing a broad spectrum of physiological and pathological processes, ranging from bacterial aggregation and slime mold morphogenesis to fish pigment patterning, wound healing, and tumor angiogenesis \cite{Murray2002}. The canonical mathematical framework for describing chemotactic dynamics is the celebrated Keller--Segel model, first introduced in the seminal works of Keller and Segel \cite{KellerSegel1970,KellerSegel1971Model,KellerSegel1971Traveling}. In its general form, the model reads
\begin{equation}\label{eq:1.1}
\begin{cases}
\partial_t u = \nabla \cdot \left( D \nabla u - \chi u \nabla \varphi(c) \right), \\[6pt]
\partial_t c = \varepsilon \Delta c + g(u,c),
\end{cases}
\end{equation}
where $u(x,t)$ denotes the cell density, and $c(x,t)$ is the concentration of the chemical signaling molecule, at spatial position $x \in \mathbb{R}^d$ and time $t \geq 0$. Here, $D > 0$ is the cell diffusion coefficient, $\varepsilon \geq 0$ is the diffusion coefficient of the chemical signal, and $\chi \neq 0$ is the chemotactic sensitivity coefficient: $\chi > 0$ corresponds to attractive chemotaxis, wherein cells migrate up the chemical gradient, while $\chi < 0$ describes repulsive chemotaxis, wherein cells migrate down the gradient. The function $\varphi(c)$ encodes the cellular sensory response to the chemical signal, and $g(u,c)$ is the reaction term governing the production and degradation of the chemical substance.

The model \eqref{eq:1.1} admits diverse biological applications depending on the specific forms of $\varphi(c)$ and $g(u,c)$. Two canonical forms of the chemotactic sensitivity function are widely used in the literature, corresponding to distinct biological sensory mechanisms: the linear response $\varphi(c) = c$, and the logarithmic response $\varphi(c) = \ln c$. The linear form was originally adopted by Keller and Segel in \rev{\cite{KellerSegel1970,KellerSegel1971Model}} to model the self-aggregation of \textit{Dictyostelium discoideum} in response to self-secreted cyclic adenosine monophosphate (cAMP). The logarithmic form, by contrast, was introduced in \rev{\cite{KellerSegel1971Traveling}} to describe wave propagation in bacterial chemotaxis, and it is consistent with the classical Weber--Fechner law of sensory transduction in biological systems.

The prototypical Keller--Segel model with logarithmic sensitivity takes the form
\begin{equation}\label{eq:1.2}
\begin{cases}
\partial_t u = \nabla \cdot \left( D \nabla u - \chi u \nabla \ln c \right), \\[6pt]
\partial_t c = \varepsilon \Delta c - \mu u c^k - \sigma c,
\end{cases}
\end{equation}
where $\mu \in \mathbb{R}$ and $\sigma \geq 0$ are constants. For $\chi, \mu > 0$, $0 \leq k < 1$ and $\sigma = 0$, system \eqref{eq:1.2} was first proposed by Keller and Segel in \cite{KellerSegel1971Traveling} to explain the traveling wave bands observed in Adler's classic bacterial chemotaxis experiments \cite{Adler1966}. Later, the same model with $k=1$ was employed in \cite{LevineSleemanNilsenHamilton2000} to describe the dynamic interactions between vascular endothelial cells and vascular endothelial growth factor (VEGF) in the early stages of tumor angiogenesis. Notably, in this biological context, the chemical diffusion coefficient $\varepsilon$ is typically small and often negligible, as the diffusive transport of VEGF is far slower than the cellular uptake and interaction with the signaling molecule \cite{LevineSleemanNilsenHamilton2000}.

Neglecting chemical diffusion ($\varepsilon = 0$) and setting $k=1$, $\sigma = 0$, we reduce system \eqref{eq:1.2} to the singular chemotaxis model
\begin{equation*}
\begin{cases}
\partial_t u = \nabla \cdot \left( D \nabla u - \chi u \nabla \ln c \right), \\[6pt]
\partial_t c = - \mu u c.
\end{cases}
\end{equation*}
In this work, we focus on the case \rev{$\chi>0$ and $\mu>0$, in which the cells are attracted by the chemical and consume it}. For notational simplicity and without loss of generality, we normalize the model parameters by setting $D = 1$ and $\mu = 1$\rev{, which can be achieved by rescaling $u$ and the space and time variables}.

To resolve the singularity at $c=0$ and simplify the nonlinear structure of the system, we employ the Cole--Hopf transformation \rev{$\mathbf{v} = -\nabla \ln c = -\nabla c / c$}, first employed in the chemotaxis setting by Levine and Sleeman \cite{LevineSleeman1997} and Wang and Hillen \cite{WangHillen2008}. We then perform \rev{the} scaling
\begin{equation*}
\rev{\tilde{t} = \chi t, \quad \tilde{x} = \sqrt{\chi}\, x, \quad \tilde{\mathbf{v}} = \sqrt{\chi}\,\mathbf{v},}
\end{equation*}
which, upon dropping the tildes for notational brevity, yields the following hyperbolic-parabolic chemotaxis system:
\begin{equation}\label{model-1}
\begin{cases}
\partial_t u - \Delta u = \nabla \cdot (u \mathbf{v}), \\[6pt]
\partial_t \mathbf{v} - \nabla u = \mathbf{0}.
\end{cases}
\end{equation}
We investigate the large-time asymptotic behavior of weak solutions to the Cauchy problem for system \eqref{model-1} on the whole space $\mathbb{R}^3$, supplemented with initial data
\begin{equation}\label{Initial}
(u, \mathbf{v})(x, 0) = (u_0, \mathbf{v}_0)(x), \quad x \in \mathbb{R}^3,
\end{equation}
and far-field asymptotic boundary conditions
\begin{equation}\label{Boundary}
(u, \mathbf{v})(x,t) \to (u_\infty, \mathbf{0}) \quad \text{as } |x| \to \infty,
\end{equation}
where $u_\infty > 0$ is a constant positive equilibrium density .

	Over the past two decades, the system \eqref{model-1} and related
	diffusion models have been studied from several perspectives. In one
	space dimension, the literature includes the existence and nonlinear
	stability of traveling waves
	\cite{JinLiWang2013,JinZou2023,LiWangZhang2013,LiWang2009,LiWang2010,MeiPengWang2015,PengWang2018,PengWang2020,Wang2013}, as well as global well-posedness, large-time behavior,
	zero-diffusion limits, and boundary-layer formation for strong solutions
	on bounded intervals
	\cite{HouLiuWangWang2018,LiPanZhao2012,LiZhao2015,MartinezWangZhao2018,PengWangZhaoZhu2018,ZhangZhu2007,ZhangDengSun2013,ZhangTanLaiSun2012,ZhangTanSun2013NARWA,ZhangTanSun2013CAM}. In several space dimensions,
	well-posedness and asymptotic behavior have been investigated both on
	bounded domains \cite{LiPanZhao2012,RebholzWangWangZerfasZhao2019} and in the whole space
	$\mathbb R^n$ \rev{\cite{DengLi2014,GuanWangLvXu2016,Hao2012,PengWenZhu2014,WangWangZhao2021,WangXiangYu2016}}
	\rev{, and boundary layers in the half-plane are analysed in
	\cite{HouWang2019}}. Local well-posedness and blow-up criteria for
	large-amplitude strong solutions are considered in
	\cite{FanZhao2012,LiLiZhao2011}, while global strong-solution results for
	large data in one dimension are obtained in
	\cite{GuoXiaoZhaoZhu2009,LiPanZhao2015,MartinezWangZhao2018}.
    
For strong solutions of \eqref{model-1} in several dimensions, decay
rates were obtained in
\cite{WangXiangYu2016,GuanWangLvXu2016,XieZhangXiaoWei2013} for small
perturbations of high regularity, typically in $H^s$ with $s\geq2$; for
instance, \cite{XieZhangXiaoWei2013} assumes small $H^2$ data together with
an additional $L^1$ condition. Most recently, Tao, Wang, Yang and Zhong
\cite{TaoWangYangZhong2025} proved, for \rev{perturbations in
$L^1\cap H^N$ $(N\geq2)$ that are small in $H^1$} and $d=2,3$, the sharp
two-sided rates
$\|\nabla^k(u-u_\infty,\mathbf v)(t)\|_{L^2}\sim(1+t)^{-\frac{d+2k}{4}}$,
their lower bounds relying on the linear argument of \cite{ChenPanTong2021}
for the isentropic Navier--Stokes system. \rev{For $r>2$ and $d=3$, only
upper bounds are available: \cite{XieZhangXiaoWei2013} gives the $L^r$ rate
$(1+t)^{-\frac32(1-\frac1r)}$ for $2\leq r\leq6$, and the $L^\infty$ rate of
$u-u_\infty$ in \cite{XieZhangXiaoWei2013,TaoWangYangZhong2025} is
$(1+t)^{-\frac54}$. These rates do not reflect the diffusion wave structure
described in Section~\ref{sec:framework}, which yields faster decay.} To our
knowledge, neither the decay of weak solutions with discontinuous initial
data nor \rev{the optimal $L^r$ rates for $r>2$ have been obtained} for
\eqref{model-1}.

	For discontinuous initial data, Peng et al.
	\cite{PengWangZhu2022,TangPeng2022} established the global existence of
 weak solutions with large-oscillations to the high-dimensional Cauchy problem for \eqref{model-1}, which provide the weak-solution framework
	needed here, but do not identify the sharp large-time decay rates of those solutions. The corresponding asymptotic problem therefore remains
	to be resolved.
The present paper addresses this problem in $\mathbb R^3$ for the weak
solution obtained as the limit of a mollification--compactness procedure.

However, discontinuous initial data cause three difficulties.
First, the second equation in \eqref{model-1} is hyperbolic. Since
$\mathbf v_0$ belongs only to $L^2\cap L^{p_0}$ with $4<p_0<6$,
$\nabla\mathbf v_0$ need not be a function, and the flow does not smooth
$\mathbf v$. Through the coupling term
$\nabla\cdot(u\mathbf v)$, this lack of regularity enters the equation for
$u$ and rules out higher-order energy estimates. Second, the decay rates beyond $L^2$ are determined by the
diffusion wave structure of \eqref{model-1}, which $L^2$ energy methods
cannot detect (see Section~\ref{sec:framework}). The Green function
approaches in \cite{HoffZumbrun1995,LiuWang1998,KobayashiShibata2002,
LiWang2025} require $H^N$ initial data, so that the high-frequency part
and the nonlinear terms are controlled by Sobolev norms of high order. For
weak solutions only zero- and first-order quantities are available, and the
high-frequency part of $\mathbf v$ is not smoothed. We therefore derive
pointwise wave-shell bounds for the low-frequency kernels and estimate the nonlinear terms in the Duhamel formula through the effective viscous flux.
Third, weak limits preserve upper bounds but not lower bounds. The lower
bounds are therefore established directly for the limiting solution, by
means of a low-frequency Duhamel representation.

A cornerstone of Hoff's approach is the introduction of the \emph{effective
viscous flux}---a linear combination of the solution variables that exhibits
enhanced intrinsic regularity even when individual components lack such
regularity. Adapting this idea to the chemotaxis system \eqref{model-1}, and
following the framework of \cite{TangPeng2022}, we define the effective
viscous flux as
\begin{equation*}
	\mathbf{F} := \nabla u + u \mathbf{v}.
\end{equation*}
By the second equation of \eqref{model-1}, $\partial_t(\nabla\times\mathbf v)=\nabla\times\nabla u=\mathbf 0$. Hence $\nabla\times\mathbf v(t)=\mathbf 0$ for all $t\geq0$ whenever $\nabla\times\mathbf v_0=\mathbf 0$ which is natural since $\mathbf v$ is a gradient under the Cole--Hopf transformation.
 Consequently,
\eqref{model-1} gives
\begin{equation}\label{flux-identities}
	\nabla\cdot\mathbf F=\partial_tu,
	\qquad
	\nabla\times\mathbf F=\nabla u\times\mathbf v,
	\qquad
	\partial_t\mathbf v+u\mathbf v=\mathbf F .
\end{equation}
Here
$\mathbf F$ is vector-valued and is controlled through both its divergence
and its curl, in contrast with the scalar flux of the
compressible Navier--Stokes equations. the Helmholtz decomposition and the $L^p$ boundedness of the
Riesz transforms yield (see \cite[Lemma~3]{TangPeng2022}), that
\begin{equation*}
	\|\nabla\mathbf F\|_{L^p}\leq C\left(\|\partial_tu\|_{L^p}
	+\|\nabla u\times\mathbf v\|_{L^p}\right),
	\qquad 1<p<\infty.
\end{equation*}
Since the right-hand side contains no derivative of $\mathbf v$, this
estimate controls $\nabla u=\mathbf F-u\mathbf v$ without differentiating the
hyperbolic component and $\mathbf v$ itself is governed by the
damped equation in \eqref{flux-identities}.

Here, we need to point out that the decay mechanism of system \eqref{model-1} is not merely
parabolic. Linearizing system \eqref{model-1} at $(u_\infty,\mathbf 0)$ gives
$\partial_tn-\Delta n=u_\infty\nabla\cdot\mathbf v$ and
$\partial_t\mathbf v=\nabla n$. Through elimination, we have
\begin{equation*}
	\partial_t^2n-\Delta\partial_tn-u_\infty\Delta n=0 .
\end{equation*}
At low frequencies with  small $|\xi|$, the eigenvalues are $\lambda_\pm=-\frac12|\xi|^2\pm i\sqrt{u_\infty}|\xi|+O(|\xi|^3)$, so the
solution behaves like a heat kernel convolved with the fundamental
solution of the wave equation, which in three dimensions is concentrated
on the sphere $|x|=\sqrt{u_\infty}\,t$. Such profiles are called
\emph{diffusion waves} introduced by Liu~\cite{Liu1985} for one-dimensional viscous conservation laws and studied for the multi-dimensional compressible Navier--Stokes equations in references
\cite{HoffZumbrun1995,HoffZumbrun1997,LiuWang1998,KobayashiShibata2002}.
For viscoelastic flows, we can also see details in \cite{Ishigaki2020,LiWang2025}. Unlike
the Navier--Stokes case, where the transverse part of the momentum is
dissipated by viscosity and decays at the heat rate, here
$\partial_t(\nabla\times\mathbf v)=\nabla\times\nabla u=\mathbf 0$, so the
condition $\nabla\times\mathbf v_0=\mathbf 0$ removes any heat-like
component and the solution is a pure diffusion wave. The mass spreads
over a spherical shell of radius $\sqrt{u_\infty}\,t$ and thickness
$\sqrt t$; hence the $L^r$ norm decays like $t^{-\beta_r}$, with
$\beta_r=\frac32(1-\frac1r)+\frac12(1-\frac2r)$, which is faster than the
heat rate for $r>2$, while the two coincide for $r=2$. 

This leads to one of the main results of this paper,
Proposition~\ref{lem:wave-shell-kernel}: the low-frequency kernels of the
linearized semigroup, acting on curl-free data ($K_0$) and on data in
divergence form ($K_{\rm div}$), satisfy for $t\geq1$ and every $N$
\begin{equation*}
	|K(x,t)|\leq C_Nt^{-a}
	\Bigl(1+\frac{\left||x|-\sqrt{u_\infty}\,t\right|}{\sqrt t}\Bigr)^{-N}
	+C_N(t+|x|)^{-N},
\end{equation*}
where $ a=2\ \text{for } K_0,$ and $ a=\tfrac52\ \text{for } K_{\rm div}$.
This pointwise description of the wave shell yields the $L^r$ bounds of
the kernels and, combined with the Duhamel formula, the optimal two-sided
decay rates $t^{-\beta_r}$ for the weak solution.

Next, we will introduce the main contributions of this work. For the global weak solution of
\eqref{model-1}--\eqref{Boundary} with rough, possibly discontinuous initial data, obtained as the limit of mollified approximations, the optimal decay rates $\beta_r=2-\frac5{2r}$ of $\|(u-u_\infty)(t)\|_{L^r}$ $(2\leq r\leq\infty)$ and
$\|\mathbf v(t)\|_{L^r}$ $(2\leq r\leq p_0)$. Moreover we identify the mechanism that the low-frequency part of the solution is a diffusion wave concentrated on a spherical shell of radius $\sqrt{u_\infty}\,t$ and thickness $\sqrt t$. This is made precise by a pointwise wave-shell estimate for the low-frequency Green
kernels, which combined with the
Duhamel formula, yields both the upper and the lower bounds for the weak solution.
Finally, we obtain the first-order decay rate $(1+t)^{-5/4}$ for $\nabla u$,
$\partial_t\mathbf v$ and the low-frequency part of $\nabla\mathbf v$, and
we further show that this cannot be extended to the full gradient of $\mathbf v$. Indeed, the velocity splits into one component inheriting the regularity of the effective viscous flux and another that decays exponentially without being smoothed for $t\geq2$.
 
\section{Preliminaries and Main Results}
\subsection{Notation and Function Spaces}\label{sec:notation}
We first fix the notation and conventions used throughout this paper.
Throughout, $C$ and $c_z$ ($z=1,2,\dots,7$) denote generic positive constants, whose values may change from line to line, depending only on the system parameters, the far-field state $u_\infty$, and the initial data norms, unless otherwise specified.

For $\ell \geq 0$ and $1 \leq r \leq \infty$, we denote by $H^\ell(\mathbb{R}^3)$ and $W^{\ell,r}(\mathbb{R}^3)$ the standard Sobolev spaces, with norms $\|\cdot\|_{\ell}$ and $\|\cdot\|_{\ell,r}$, respectively.
When $\ell=0$, we write $\|\cdot\|_{L^r} := \|\cdot\|_{0,r}$ for the $L^r(\mathbb{R}^3)$ norm, and $\|\cdot\| := \|\cdot\|_{L^2}$ for the $L^2(\mathbb{R}^3)$ norm for brevity.
For any Banach space $X$, we write $X$ in place of $X^3$ for vector-valued functions, and for an interval $I \subset [0,\infty)$, we denote by $C^1(I;X)$ the space of continuous functions $f: I \to X$ whose distributional derivative $f' \in C(I;X)$.

For $s \in \mathbb{R}$, the fractional Laplacian (pseudodifferential operator) is defined by
\begin{equation*}
\Lambda^s f := (-\Delta)^{s/2} f = \mathfrak{F}^{-1}\left( |\xi|^s \hat{f}(\xi) \right),
\end{equation*}
where $\hat{f} = \mathfrak{F}f$ and $\mathfrak{F}^{-1}$ denote the Fourier transform and its inverse on $\mathbb{R}^3$, respectively:
\begin{align*}
\hat{f}(\xi) = \frac{1}{(2\pi)^{3/2}} \int_{\mathbb{R}^3} e^{-i x \cdot \xi} f(x) \, \mathrm{d}x, \qquad
\mathfrak{F}^{-1} g(x) = \frac{1}{(2\pi)^{3/2}} \int_{\mathbb{R}^3} e^{i x \cdot \xi} g(\xi) \, \mathrm{d}\xi,
\end{align*}
for all $f,g \in L^1(\mathbb{R}^3)$, with $x \cdot \xi := \sum_{j=1}^3 x_j \xi_j$ denoting the Euclidean inner product on $\mathbb{R}^3$.
The homogeneous Sobolev space $\dot{H}^s(\mathbb{R}^3)$ is equipped with the norm $\|f\|_{\dot{H}^s} := \|\Lambda^s f\|$.

We next introduce the frequency decomposition used throughout the paper.
Let $\phi \in C_c^\infty(\mathbb{R}^3)$ be a radial cutoff function satisfying
\begin{equation*}
\phi(\xi) =
\begin{cases}
1, & |\xi| \leq 1, \\
0, & |\xi| \geq 2.
\end{cases}
\end{equation*}
For any $f \in L^2(\mathbb{R}^3)$, we define its low-frequency and high-frequency components by
\begin{equation*}
f^l(x) := \mathfrak{F}^{-1}\left( \phi(\xi) \hat{f}(\xi) \right)(x), \quad f^h(x) := \mathfrak{F}^{-1}\left( (1-\phi(\xi)) \hat{f}(\xi) \right)(x).
\end{equation*}
It follows immediately from the definition that $f = f^l + f^h$.
Moreover, for any integers $k_0 \leq k \leq k_1$ and $f \in H^{k_1}(\mathbb{R}^3)$, there holds
\begin{equation*}
\|\nabla^k f^l\| \leq C \|\nabla^{k_0} f^l\|, \quad \|\nabla^k f^h\| \leq C \|\nabla^{k_1} f^h\|,
\end{equation*}
where the constant $C$ depends only on $k,k_0,k_1$. For the far-field state $u_\infty$, we fix positive constants $\underline{u}, \bar{u}$ such that
\begin{equation}\label{density B}
\underline{u} < u_\infty < \bar{u}.
\end{equation}


Throughout the paper, for nonnegative quantities $A$ and $B$, we write $A\lesssim B$ if there exists a positive constant $C$, independent of the variables under consideration, such that $A\leq CB$. We write $A\asymp B$ if both $A\lesssim B$ and $B\lesssim A$ hold. The implicit constants may depend on fixed parameters of the
problem and on the chosen cutoff function, but not on time, frequency,
or the mollification parameter.
We next state the definition of weak solutions to the Cauchy problem \eqref{model-1}--\eqref{Boundary}.
\begin{definition}\label{def:weak_sol}
	A pair $(u, \mathbf{v})$ is called a weak solution of \eqref{model-1}--\eqref{Boundary} if it is suitably integrable, and for all test functions $\Psi \in C_c^\infty(\mathbb{R}^3 \times [0,\infty))$, there holds
	\begin{equation*}
	\int_{\mathbb{R}^3} u_0 \Psi(\cdot,0) \, \mathrm{d}x + \int_0^\infty \int_{\mathbb{R}^3} \left( u \partial_t \Psi - \nabla u \cdot \nabla \Psi \right) \mathrm{d}x \mathrm{d}t = \int_0^\infty \int_{\mathbb{R}^3} u \mathbf{v} \cdot \nabla \Psi \, \mathrm{d}x \mathrm{d}t,
	\end{equation*}
	and for each $j=1,2,3$,
	\begin{equation*}
	\int_{\mathbb{R}^3} \mathbf{v}_0^j \Psi(\cdot,0) \, \mathrm{d}x + \int_0^\infty \int_{\mathbb{R}^3} \left( \mathbf{v}^j \partial_t \Psi - u \partial_{x_j} \Psi \right) \mathrm{d}x \mathrm{d}t = 0.
	\end{equation*}
\end{definition}

Let $n := u - u_\infty$ denote the density perturbation around the far-field state.
Then the Cauchy problem \eqref{model-1}--\eqref{Boundary} can be rewritten as
\begin{equation}\label{rmodel-1}
	\begin{cases}
		n_t - \Delta n - u_\infty \nabla \cdot \mathbf{v} = \nabla \cdot (n \mathbf{v}), \\
		\mathbf{v}_t - \nabla n = 0, \\
		(n, \mathbf{v})(x,0) = (u_0 - u_\infty, \mathbf{v}_0)(x).
	\end{cases}
\end{equation}

Let $n = u - u_\infty$ and $U = (n, \mathbf{v})^T$. The system can be rewritten in terms of the perturbation as
	\begin{equation*}
		n_t - \Delta n - u_\infty \nabla \cdot \mathbf{v} = \nabla \cdot (n\mathbf{v}), \qquad \mathbf{v}_t - \nabla n = 0.
	\end{equation*}
	Accordingly, we define the linearized operator $B$ as
\begin{equation*}
	B := \begin{pmatrix}
		\Delta & u_\infty \operatorname{div} \\
		\nabla & 0
	\end{pmatrix}. 
\end{equation*}
By semigroup theory for evolution equations, the solution $U(t)$ admits the
following Duhamel representation
\begin{equation}\label{gsl}
	U(t)= e^{tB} U_0 + \int_0^t e^{(t-s)B}
	\begin{pmatrix} \nabla \cdot (n \mathbf{v})(s) \\ \mathbf 0 \end{pmatrix}
	\mathrm{d}s,
\end{equation}
where $U_0 = (n_0, \mathbf{v}_0)^T = (u_0 - u_\infty, \mathbf{v}_0)^T$.

We first recall the global existence result for weak solutions with
discontinuous initial data, adapted from \rev{\cite{TangPeng2022}}.

\begin{lemma}\label{lem:existence}
	Let $\underline{u}, \bar{u}, u_\infty$ be positive constants satisfying \eqref{density B}, and fix $4 < p_0 < 6$.
	Assume the initial data satisfy
	\begin{equation}\label{L1-1c}
	u_0 - u_\infty \in L^2(\mathbb{R}^3), \quad \mathbf{v}_0 \in L^2(\mathbb{R}^3) \cap L^{p_0}(\mathbb{R}^3), \quad u_0 \geq 0, \quad \nabla \times \mathbf{v}_0 = \mathbf{0},
	\end{equation}
	and there exists a constant $M > 0$ such that $\|\mathbf{v}_0\|_{L^{p_0}} \leq M$.
	Then there exists $\epsilon = \epsilon(M) > 0$ such that if
	\begin{equation}\label{L1-2c}
	\|u_0 - u_\infty\|^2 + \|\mathbf{v}_0\|^2 = C_0 \leq \epsilon,
	\end{equation}
	the Cauchy problem $\eqref{model-1} -\eqref{Boundary}$ admits a global weak solution $(u, \mathbf{v})$ in the sense of Definition \ref{def:weak_sol}, satisfying
	\begin{equation}\label{L1-1}
	\begin{split}
	&u - u_\infty \in L^\infty([0,\infty); L^2(\mathbb{R}^3)) \cap C((0,\infty); C(\mathbb{R}^3)), \quad \nabla u \in L^2_{\operatorname{loc}}([0,\infty); L^2(\mathbb{R}^3)), \\
	&\mathbf{v} \in L^\infty([0,\infty); L^2(\mathbb{R}^3) \cap L^{p_0}(\mathbb{R}^3)) \cap C([0,\infty); H^{-1}(\mathbb{R}^3)),
	\end{split}
	\end{equation}
	and the uniform energy estimate
	\begin{equation*}\label{L1-2}
	\begin{split}
	&\sup_{0 \leq t \leq T} \left( \|n\|^2 + \|\mathbf{v}\|^2 + \sigma \|\nabla n\|^2 + \sigma^2 \|n_t\|^2 + \sigma^2 \|\mathbf{v}_t\|^2 + \|\mathbf{v}\|_{L^4}^4 \right) \\
	&+ \int_0^T \left( \|\nabla n\|^2 + \sigma \|n_t\|^2 + \sigma^2 \|\nabla n_t\|^2 + \|\mathbf{v}\|_{L^4}^4 \right) \mathrm{d}t \leq C_0^\theta,
	\end{split}
	\end{equation*}
	for all $T > 0$, where $\theta > 0$ depends only on the system parameters, $\sigma(t) := \min\{1,t\}$, and the density satisfies the uniform bound
	\begin{equation}\label{L1-3}
	\underline{u} \leq u(x,t) \leq \bar{u}, \quad \text{for all } t \geq 1, \, x \in \mathbb{R}^3.
	\end{equation}
\end{lemma}

Inspired by the conclusion of \cite[Theorem 1.2]{PengWenZhu2014} and its proof process, we get the following proposition for classical solutions with initial data satisfying the small-energy condition \eqref{L1-2c}.
\begin{lemma}\label{ppp}
	Let $u_\infty, M, \epsilon, C_0$ be given as in Lemma \ref{lem:existence}.
	Assume the initial data satisfy $(u_0 - u_\infty, \mathbf{v}_0) \in H^3(\mathbb{R}^3)$, together with \eqref{L1-1c} and \eqref{L1-2c}.
	Then the Cauchy problem \eqref{model-1}--\eqref{Boundary} admits a classical solution $(u, \mathbf{v})$ satisfying \eqref{L1-1}--\eqref{L1-3}, and for any $T > 0$,
	\begin{equation*}
	\sup_{t \in [0,T]} \|(u - u_\infty, \mathbf{v})\|_{H^3}^2 + \int_0^T \left( \|\nabla u\|_{H^3}^2 + \|\nabla \mathbf{v}\|_{H^2}^2 \right) \mathrm{d}t \leq C(T),
	\end{equation*}
	where $C(T)$ is a continuous function depending only on $T$ and the initial data.
\end{lemma}

\subsection{Main Theorem}\label{sec:main}
We now state the main result for the weak solution generated by the
\rev{mollification} procedure. We use the decomposition
$f=f^l+f^h$ of Section~\ref{sec:notation}, with $\phi(\xi)$ replaced by
$\phi(\xi/q_0)$\rev{, still denoted by $\phi(\xi)$, for a fixed
$q_0\in(0,\sqrt{u_\infty/2})$. Thus $\phi(\xi)=1$ for $|\xi|\leq q_0$, and}
$\widehat{f^l}$ is supported in $\{|\xi|\leq q_*\}$ with
\rev{$q_*:=2q_0<\sqrt{2u_\infty}$. We write $P_lf:=f^l$, $n:=u-u_\infty$ and}
\begin{equation*}
	\rev{\beta_r:=2-\frac{5}{2r},\qquad 1\leq r\leq\infty .}
\end{equation*}
\rev{All constants below may depend on}
$u_\infty$, the bounds in \eqref{density B}, $p_0$, $M$ and the fixed
cutoff, but are independent of $t$ and of the mollification parameter
$\delta$.

\begin{theorem}\label{th2}
	Under the assumptions of Lemma~\ref{lem:existence}, \rev{with $C_0$
	smaller if necessary, let $(u,\mathbf v)$ be the global weak solution
	obtained as the limit of the mollified solutions, and assume that}
	\begin{equation*}
		N_0:=
		\left\|(n_0,\mathbf v_0)\right\|_{L^1}
		<\infty .
	\end{equation*}

	\noindent \textbf{Upper bounds.}
	For all $t\geq1$,
	\begin{equation*}
		\begin{aligned}
			\left\|n(t)\right\|_{L^r}
			&\leq C(N_0)(1+t)^{\rev{-\beta_r}},
			&&2\leq r\leq\infty,\\
			\left\|\mathbf v(t)\right\|_{L^p}
			&\leq C(N_0)(1+t)^{\rev{-\beta_p}},
			&&2\leq p\leq p_0 .
		\end{aligned}
	\end{equation*}
	\rev{Moreover, there exists $T_1\geq1$ such that, for all $t\geq T_1$,
	\begin{equation*}
		\|\nabla u(t)\|_{L^2}+\|\nabla\mathbf v^l(t)\|_{L^2}
		\leq C(N_0)(1+t)^{-\frac54}.
	\end{equation*}}
	\noindent\textbf{Lower bounds.}
	Suppose \rev{in addition} that the initial data \rev{satisfy} the
	non-degeneracy condition
	\begin{equation}\label{2thg-1}
		\exists\,\eta\in(0,q_0),\ c_0>0
		\quad\text{such that}\quad
		|\widehat{n}_0(\xi)|\geq c_0,\qquad
		\widehat{\mathbf v}_0(\xi)=\mathbf{0},
		\quad 0<|\xi|\leq\eta.
	\end{equation}
	\rev{Then, for every $r\in[2,\infty]$ and $p\in[2,p_0]$, there exist
	$T_r,T_p\geq1$ and $c_r,c_p>0$, depending also on
	$c_0$, $\eta$ and $N_0$,} such that
	\begin{equation*}
		\begin{aligned}
			\left\|n(t)\right\|_{L^r}
			&\geq c_r(1+t)^{-\beta_r},
			&&t\geq T_r,\\
			\left\|\mathbf v(t)\right\|_{L^p}
			&\geq c_p(1+t)^{-\beta_p},
			&&t\geq T_p .
		\end{aligned}
	\end{equation*}
	Furthermore, \rev{there exist $T\geq1$ and $c>0$ such that, for all
	$t\geq T$,}
	\begin{equation}\label{first-low-bound}
		\min\left\{
		\|\nabla u(t)\|_{L^2},
		\|\nabla\mathbf v\rev{^l}(t)\|_{L^2}
		\right\}
		\geq c(1+t)^{-\frac54}.
	\end{equation}
\end{theorem}
\rev{\begin{remark}\label{rem:no-smoothing}
Theorem~\ref{th2} gives no rate for the full gradient $\nabla\mathbf v$,
because the flow does not improve the regularity of $\mathbf v$ for
$t\geq2$. That is,  if $2\leq t_0<t$, then
$\nabla\mathbf v(t)\in L^2$ if and only if $\nabla\mathbf v(t_0)\in L^2$.
 The proof is given after Lemma~\ref{pL5}.\end{remark}}

\rev{Since the high-frequency part of the solution decays faster than
$(1+t)^{-\beta_r}$, the rates in Theorem~\ref{th2} are determined by the
low-frequency part. The proof relies on the following two results for the
linearized semigroup, which are proved in Section~4 and
Section~\ref{sec:wave}, respectively.}
\begin{proposition}\label{th1}
Assume $\nabla\times\mathbf{v}_0=\mathbf{0}$ \rev{and $U_0\in L^1$}, and let $q_0,q_*$ and $\phi$
be as \rev{above}. Let $k>-\frac{3}{2}$ and $2\leq r\leq\infty$.
Then there exists a constant $C=C(k,r)>0$ such that
\begin{equation}\label{Lstb1}
	\|\Lambda^k P_l e^{tB}U_0\|_{L^r}
	\leq
	C(1+t)^{-\frac{3}{2}(1-\frac{1}{r})-\frac{k}{2}}
	\|U_0\|_{L^1},
	\qquad t\geq0 .
\end{equation}
Moreover, suppose \eqref{2thg-1}. Then there exist \rev{$T\geq1$ and, for
every $r\in[2,\infty]$, a constant $c_r>0$} such that the linearized solution
$(\bar n^l,\bar{\mathbf v}^{\,l})^T=P_l e^{tB}U_0$ satisfies
\begin{equation}\label{Lstb2}
	\min\left\{
	\|\bar n^l(t)\|_{L^r},
	\|\bar{\mathbf v}^{\,l}(t)\|_{L^r}
	\right\}
	\geq c_r(1+t)^{-\beta_r},
	\qquad t\geq T\rev{.}
\end{equation}
\end{proposition}

\begin{proposition}\label{lem:wave-shell-kernel}
	Let $P_l$ be as \rev{above} and $\tau\geq0$. For
	$U_0=(n_0,\mathbf v_0)^T$ with $\nabla\times\mathbf v_0=\mathbf 0$ and for
	$f:\mathbb R^3\to\mathbb R^3$, we write
	\[
	P_le^{\tau B}U_0=K_0(\cdot,\tau)*U_0,
	\qquad
	\mathcal K_{\rm div}(\tau)f
	:=
	P_l e^{\tau B}
	\begin{pmatrix}
		\nabla\cdot f\\
		\mathbf 0
	\end{pmatrix}
	=K_{\rm div}(\cdot,\tau)*f,
	\]
	with matrix-valued kernels $K_0$ and $K_{\rm div}$.
	Then for every integer $N\geq1$ there exists a constant $C_N>0$ such that\rev{,} for
	$\tau\geq1$,
	\begin{equation}\label{wave-shell-kernel-pointwise}
		\begin{aligned}
			|K_0(x,\tau)|
			&\leq C_N\tau^{-2}
			\Bigl(1+\frac{\left||x|-\sqrt{u_\infty}\tau\right|}{\sqrt\tau}\Bigr)^{-N}
			+C_N(\tau+|x|)^{-N},\\
			|K_{\rm div}(x,\tau)|
			&\leq C_N\tau^{-\frac52}
			\Bigl(1+\frac{\left||x|-\sqrt{u_\infty}\tau\right|}{\sqrt\tau}\Bigr)^{-N}
			+C_N(\tau+|x|)^{-N}.
		\end{aligned}
	\end{equation}
	Consequently, for every $1\leq r\leq\infty$ and $\tau\geq0$,
	\begin{equation}\label{wave-shell-kernel-Lr}
		\|K_0(\tau)\|_{L^r}\leq C_r(1+\tau)^{-\beta_r},
		\qquad
		\|K_{\rm div}(\tau)\|_{L^r}\leq C_r(1+\tau)^{-\frac52(1-\frac1r)}.
	\end{equation}
\end{proposition}

\begin{remark}
\rev{For $k=0$ and $r>2$, \eqref{Lstb1} is not sharp. Specifically,
\eqref{wave-shell-kernel-Lr} improves it to
$C(1+t)^{-\beta_r}\|U_0\|_{L^1}$, which matches \eqref{Lstb2}. The bound
\eqref{Lstb1} and the case $r=2$ of \eqref{Lstb2} follow from the spectral
analysis of the linearized operator, in the spirit of \cite{HuWu2020}. For
$r>2$, \eqref{Lstb2} follows by interpolation from the case $r=2$ and the
bound $\|K_0(t)\|_{L^1}\leq C(1+t)^{\frac12}$.}
\end{remark}

\begin{remark}
	For $r=\infty$ and $r=1$, the bounds \eqref{wave-shell-kernel-Lr} agree
	with the $L^\infty$ and $L^1$ estimates for the kernels of the strongly
	damped wave equation in \cite[Theorem~3.1]{KobayashiShibata2002} and
	\cite{Shibata2000}; see also \cite[Lemmas~2.6 and~3.3]{LiWang2025}.
	The pointwise bound \eqref{wave-shell-kernel-pointwise} shows in
	addition that the kernels are concentrated in the wave shell
	$\left||x|-\sqrt{u_\infty}\tau\right|\lesssim\sqrt\tau$.
\end{remark}
\subsection{Proof framework}\label{sec:framework}
We now outline the proof framework for Theorem~\ref{th2}.
We first claim Proposition~\ref{th1} and
Proposition~\ref{lem:wave-shell-kernel} are stated in advance, which are
used throughout Section~\ref{sec:proof}. And Proposition~\ref{th1} and
Proposition~\ref{lem:wave-shell-kernel} are proved in
Section~\ref{sec:linear} and Section~\ref{sec:wave}, respectively.

During the proof, there is a fundamental challenge the initial data
$(u_0-u_\infty,\mathbf{v}_0)$ have only $L^2\cap L^1$ regularity and may be
discontinuous, which is insufficient for classical solution theory. We also
assume $\nabla\times\mathbf{v}_0=\mathbf{0}$; this condition is essential
for excluding the non-decaying transverse Fourier modes. To circumvent the
regularity issue, we construct mollified approximations:
\begin{equation}\label{initial mo}
	(n_0^\delta,\mathbf{v}_0^\delta)
	=(j_\delta*n_0,j_\delta*\mathbf{v}_0)\in H^3(\mathbb{R}^3),
\end{equation}
where $n_0=u_0-u_\infty$, $j_\delta(x)=\delta^{-3}j(x/\delta)$, and
$j\in C_c^\infty(\mathbb{R}^3)$ is a nonnegative radial mollifier satisfying
$\int_{\mathbb{R}^3}j(x)\,dx=1$.

The upper bounds follow from the uniform estimates and lower
semicontinuity. For the lower bounds, we estimate the linear part from below using \eqref{Lstb2}. To show that the nonlinear remainder is of lower order, we use Plancherel's theorem in $L^2$ (Lemma~\ref{pL9}) and Proposition~\ref{lem:wave-shell-kernel} in $L^r$ for $r>2$.

 Finally, the low-frequency Duhamel
formula with one additional Fourier weight gives the \rev{gradient lower
bound} \eqref{first-low-bound}.
The estimates above hold for the mollified solutions uniformly in
$\delta$, and a compactness argument yields a global weak solution as
their limit, to which the upper bounds pass by weak lower semicontinuity
(Section~\ref{subsec:limit}). 

The remainder of the paper is organized as follows.
Section~\ref{sec:proof} constructs the approximate solutions, derives the
uniform estimates, passes to the limit and proves Theorem~\ref{th2}.
Section~\ref{sec:linear} proves Propositions~\ref{th1}, 
and Section~\ref{sec:wave} proves Propositions~~\ref{lem:wave-shell-kernel}.

\section{Proof of Theorem \ref{th2}}\label{sec:proof}
Consider the following approximate system:
\begin{equation}\label{approximate system}
\begin{cases}
\partial_t n^\delta - \Delta n^\delta
= \nabla \cdot (n^\delta \mathbf{v}^\delta) + u_\infty\nabla \cdot \mathbf{v}^\delta, \\
\partial_t \mathbf{v}^\delta - \nabla n^\delta = \mathbf{0},
\end{cases}
\end{equation}
with initial data $(n_0^\delta, \mathbf{v}_0^\delta)$ defined as in
\eqref{initial mo}. By Lemma~\ref{ppp}, these mollified initial data
generate classical solutions \rev{$(n^\delta,\mathbf{v}^\delta)$}. Since
convolution commutes with curl,
$\nabla\times\mathbf{v}_0^\delta=j_\delta*(\nabla\times\mathbf{v}_0)=\mathbf{0}$,
and the second equation of \eqref{approximate system} gives
\begin{equation*}
	\partial_t(\nabla\times\mathbf{v}^\delta)
	=\nabla\times\nabla n^\delta
	=\mathbf{0},
	\qquad
	\nabla\times\mathbf{v}^\delta(\cdot,t)=\mathbf{0}
	\quad\text{for all }t\geq 0.
\end{equation*}
For notational convenience, we drop the superscript $\delta$ and denote the
approximate solution by $(n, \mathbf{v})$ \rev{until the passage to the
limit; all constants are independent of $\delta$.} We define the decay
energy functional
\begin{equation*}
\mathcal M(t)(t) = \sup_{0 \leq \tau \leq t} \left\{ (1+\tau)^{\frac{3}{4}}
\left( \|n(\tau)\| + \|\mathbf{v}(\tau)\| \right) \right\}.
\end{equation*}
We employ the
frequency decomposition $f=f^l+f^h$. The analysis of the low-frequency part
is given in the following lemma.
\begin{lemma}\label{pL1}
	Assume the notations and hypotheses of \rev{Theorem}~\ref{th2}. Then
	\begin{equation*}
		\left\| \left( n^l, \mathbf{v}^l \right)(t) \right\|_{\rev{L^2}}
		\leq C (1+t)^{-\frac{3}{4}} \left( N_0 + C_0^{\frac{\theta}{2}} \mathcal M(t) \right)
	\end{equation*}
	for all $t \geq 0$.
\end{lemma}
\begin{proof}
	Applying the Fourier transform and the operator $\mathfrak{F}^{-1}(\phi(\xi))$ to \eqref{gsl} successively, we obtain
	\begin{equation}\label{L3e}
		U^l(t) = e^{tB} U_0^l + \int_0^t e^{(t-s)B} \rev{\begin{pmatrix} \nabla \cdot (n\mathbf{v})(s) \\ 0 \end{pmatrix}^l} ds.
	\end{equation}
	Combining \eqref{Lstb1} and \eqref{L3e}, for $r=2$ and $k=0$, we deduce that
	\begin{equation*}
		\begin{aligned}
			\left\| \left( n^l, \mathbf{v}^l \right)(t) \right\|
			&\rev{\leq C (1+t)^{-\frac{3}{4}} N_0 + C \int_0^t (1+t-s)^{-\frac{5}{4}} \|n(s)\mathbf{v}(s)\|_{L^1} ds} \\
			&\rev{\leq C \left( (1+t)^{-\frac{3}{4}} N_0 + \int_0^t (1+t-s)^{-\frac{5}{4}} \|n(s)\| \|\mathbf{v}(s)\| ds \right)} \\
			&\rev{\leq C \left( (1+t)^{-\frac{3}{4}} N_0 + C_0^{\frac{\theta}{2}} \mathcal M(t) \int_0^t (1+t-s)^{-\frac{5}{4}} (1+s)^{-\frac{3}{4}} ds \right)} \\
			&\leq C (1+t)^{-\frac{3}{4}} \left( N_0 + C_0^{\frac{\theta}{2}} \mathcal M(t) \right).
		\end{aligned}
	\end{equation*}
	This completes the proof of Lemma \ref{pL1}.
\end{proof}

Lemma~\ref{pL1} bounds the low-frequency part of $U$ in terms of $\mathcal M(t)$.
To close this bound, we combine it with an energy estimate for the full
solution, in which the high-frequency part is damped, so that $U$ is
controlled by its low-frequency part. The equation for $\mathbf v$
contains no dissipative term, while dissipation for $\mathbf v$ is obtained from
the coupling with $n$. In this part, since $\nabla\times\mathbf v=\mathbf 0$, we use the fact that $\nabla(\nabla\cdot\mathbf v)=\Delta\mathbf v$.

\begin{lemma}\label{pL2}
	Assume the notations and hypotheses of \rev{Theorem}~\ref{th2}. Then there
	exists a constant $C>0$\rev{, depending on $N_0$ and $C_0$,} such that
	\begin{equation}\label{L1e1}
		\|U(t)\|_{L^2}
		=\|n(t)\|_{L^2}+\|\mathbf v(t)\|_{L^2}
		\leq C(1+t)^{-\frac34},
		\qquad t\geq\rev{0} .
	\end{equation}
\end{lemma}

\begin{proof}
	Multiplying the first equation in \eqref{rmodel-1} by $n$ and the second
	one by $u_\infty\mathbf v$, then adding the resulting identities and
	integrating over $\mathbb R^3$, we obtain
	\begin{equation*}
		\frac12\frac{d}{dt}
		\left(\|n\|_{L^2}^2+u_\infty\|\mathbf v\|_{L^2}^2\right)
		+\|\nabla n\|_{L^2}^2
		=-\int_{\mathbb R^3}n\mathbf v\cdot\nabla n\,dx .
	\end{equation*}
	The nonlinear term is estimated by H\"{o}lder's inequality, the
Gagliardo--Nirenberg inequality, and Young's inequality:
	\begin{equation*}
		\begin{aligned}
			\left|\int_{\mathbb R^3}n\mathbf v\cdot\nabla n\,dx\right|
			&\leq\|n\|_{L^4}\|\mathbf v\|_{L^4}\|\nabla n\|_{L^2}
			\leq C\|n\|_{L^2}^{\frac14}\|\nabla n\|_{L^2}^{\frac74}
			\|\mathbf v\|_{L^4}\\
			&\leq\frac14\|\nabla n\|_{L^2}^2
			+C\|n\|_{L^2}^{2}\|\mathbf v\|_{L^4}^{8} .
		\end{aligned}
	\end{equation*}
	It follows from \eqref{L1-2} that $\|\mathbf v(t)\|_{L^4}^4\leq C_0^\theta$ for all
	$t\geq0$. With $E_0(t):=\|n(t)\|_{L^2}^2+u_\infty\|\mathbf v(t)\|_{L^2}^2$, we have
	$\|n\|_{L^2}^2\|\mathbf v\|_{L^4}^8\leq C_0^\theta\|\mathbf v\|_{L^4}^4E_0$, and
	\begin{equation}\label{L2-energy-routeA}
		\frac{d}{dt}E_0(t)+\|\nabla n(t)\|_{L^2}^2
		\leq g(t)E_0(t),
	\end{equation}
where $g(t)=CC_0^\theta\|\mathbf v(t)\|_{L^4}^4.$
	Using \eqref{L1-2} again, we further get
	\begin{equation}\label{L2-L4-integrability}
	\int_0^\infty g(s)\,ds\leq CC_0^{2\theta},
		\qquad
		\sup_{t\geq0}E_0(t)\leq CC_0^\theta .
	\end{equation}
    
	We next use the high-frequency compensating energy. To this end, define
	\begin{equation*}
		\mathcal E(t):=D_1E_0(t)
		+\int_{\mathbb R^3}\Lambda^{-2}\mathbf v^h\cdot\nabla n^h\,dx ,
	\end{equation*}
	where $D_1>0$ will be chosen below. Since the Fourier supports of $n^h$
	and $\mathbf v^h$ are separated from the origin,
	$\left|\int_{\mathbb R^3}\Lambda^{-2}\mathbf v^h\cdot\nabla n^h\,dx\right|
	\leq C\|\mathbf v^h\|_{L^2}\|n^h\|_{L^2}\leq CE_0(t)$. Thus, with $D_1$
	sufficiently large,
	\begin{equation}\label{E1-equivalence}
		c_1E_0(t)\leq\rev{\mathcal E}(t)\leq c_2E_0(t)
	\end{equation}
	for some constants $c_1,c_2>0$ independent of $t$.
Since $\partial_t\mathbf v^h=\nabla n^h$,
	$\partial_tn^h=\Delta n^h+u_\infty\nabla\cdot\mathbf v^h
	+(\nabla\cdot(n\mathbf v))^h$, where $-\Lambda^{-2}\Delta=I$ and
	$\|\Lambda^{-1}\nabla\cdot\mathbf v^h\|_{L^2}=\|\mathbf v^h\|_{L^2}$, we obtain
	\begin{equation*}
		\frac{d}{dt}\int_{\mathbb R^3}\Lambda^{-2}\mathbf v^h\cdot\nabla n^h\,dx
		+u_\infty\|\mathbf v^h\|_{L^2}^2
		=\|n^h\|_{L^2}^2
		-\int_{\mathbb R^3}\mathbf v^h\cdot\nabla n^h\,dx
		-\int_{\mathbb R^3}\Lambda^{-2}(\nabla\cdot\mathbf v^h)
		\bigl(\nabla\cdot(n\mathbf v)\bigr)^h\,dx .
	\end{equation*}
	On the right-hand side, $\|n^h\|_{L^2}\leq C\|\nabla n\|_{L^2}$ and
	$$\bigl|\int\mathbf v^h\cdot\nabla n^h\,dx\bigr|
	\leq\frac{u_\infty}4\|\mathbf v^h\|_{L^2}^2+C\|\nabla n\|_{L^2}^2.$$
	Moreover, $\Lambda^{-2}\nabla\nabla\cdot$ is bounded on $L^2$, the last term is
	bounded by
	\begin{equation*}
		\begin{aligned}
			C\|\mathbf v^h\|_{L^2}\|n\mathbf v\|_{L^2}
			&\leq\frac{u_\infty}4\|\mathbf v^h\|_{L^2}^2
			+C\|n\|_{L^4}^2\|\mathbf v\|_{L^4}^2
			\leq\frac{u_\infty}4\|\mathbf v^h\|_{L^2}^2
			+C\|n\|_{L^2}^{\frac12}\|\nabla n\|_{L^2}^{\frac32}\|\mathbf v\|_{L^4}^2\\
			&\leq\frac{u_\infty}4\|\mathbf v^h\|_{L^2}^2
			+\|\nabla n\|_{L^2}^2+C\|n\|_{L^2}^2\|\mathbf v\|_{L^4}^8 .
		\end{aligned}
	\end{equation*}
	Hence
	\begin{equation}\label{L2-high-frequency-compensated}
		\frac{d}{dt}\int_{\mathbb R^3}\Lambda^{-2}\mathbf v^h\cdot\nabla n^h\,dx
		+\frac{u_\infty}{2}\|\mathbf v^h\|_{L^2}^2
		\leq C\|\nabla n\|_{L^2}^2+g(t)E_0(t) .
	\end{equation}
	Adding $D_1\times$\eqref{L2-energy-routeA} to
	\eqref{L2-high-frequency-compensated} and choosing $D_1$ sufficiently
	large, we obtain
	\begin{equation*}
		\frac{d}{dt}\mathcal E(t)
		+\frac{D_1}{2}\|\nabla n\|_{L^2}^2
		+\frac{u_\infty}{2}\|\mathbf v^h\|_{L^2}^2
		\leq Cg(t)\mathcal E(t).
	\end{equation*}
	Since $\|\nabla n\|_{L^2}\geq c\|n^h\|_{L^2}$ and
	$E_0\leq C\bigl(\|(n^h,\mathbf v^h)\|_{L^2}^2
	+\|(n^l,\mathbf v^l)\|_{L^2}^2\bigr)$, it follows from
	\eqref{E1-equivalence} that
	\begin{equation}\label{M1-differential-routeA}
		\frac{d}{dt}\mathcal E(t)+c\,\mathcal E(t)
		\leq C\|(n^l,\mathbf v^l)(t)\|_{L^2}^2
		+Cg(t)\mathcal E(t) .
	\end{equation}
	By Lemma~\ref{pL1},
	\begin{equation*}
		\|(n^l,\mathbf v^l)(t)\|_{L^2}^2
		\leq C(1+t)^{-\frac32}
		\left(N_0^2+C_0^\theta\mathcal M^2(t)\right).
	\end{equation*}
	Applying Gronwall's inequality to \eqref{M1-differential-routeA}, using $\exp\bigl(C\int_s^tg(\tau)\,d\tau\bigr)\leq e^{CC_0^{2\theta}}$
	by \eqref{L2-L4-integrability}, the monotonicity of $\mathcal M$, and
	splitting the convolution integral at $t/2$, we get
	\begin{equation*}
		\begin{aligned}
			\mathcal E(t)
			&\leq Ce^{-ct}\mathcal E(0)
			+C\int_0^te^{-c(t-s)}(1+s)^{-\frac32}\,ds
			\left(N_0^2+C_0^\theta\mathcal M^2(t)\right)\\
			&\leq C(1+t)^{-\frac32}
			\left(C_0+N_0^2+C_0^\theta\mathcal M^2(t)\right),
		\end{aligned}
	\end{equation*}
	where we used $\mathcal E(0)\leq c_2E_0(0)\leq CC_0$ by
	\eqref{L1-2c}. Using \eqref{E1-equivalence} and
	$\|U\|_{L^2}^2\leq CE_0$, we obtain
	\begin{equation*}
		(1+t)^{\frac32}\|U(t)\|_{L^2}^2
		\leq C\bigl(C_0+N_0^2\bigr)+CC_0^\theta\mathcal M^2(t).
	\end{equation*}
	Taking the supremum over $[0,t]$ and recalling the definition of
	$\mathcal M$, we get
	$\mathcal M^2(t)\leq C\bigl(C_0+N_0^2\bigr)
	+CC_0^\theta\mathcal M^2(t)$. Since $\mathcal M(t)<\infty$ for
	every $t$ by \eqref{L2-L4-integrability}, choosing the small-energy
	constant $C_0$ such that $CC_0^\theta\leq\frac12$ yields
	\eqref{L1e1}.
\end{proof}
Our next goal is to derive the decay rates of the first-order quantities
$\nabla n$, $\partial_t n$ and $\mathbf F$.
\begin{lemma}\label{pL3}
	Assume the notations and hypotheses of Theorem~\ref{th2}. Then
	there exist constants $C(N_0),\kappa>0$, independent of the
	mollification parameter, such that, for all $t\geq1$,
	\begin{equation}\label{L3-1}
		\|\nabla n(t)\|
		+\|\partial_t n(t)\|
		+\|\mathbf F(t)\|
		\leq C(N_0)(1+t)^{-\frac34}.
	\end{equation}
	Moreover, with $D_4:=2/\kappa$,
	\begin{equation}\label{L3-2}
		\int_1^t
		e^{-\frac{t-\tau}{D_4}}
		\left(
		\|\partial_\tau n(\tau)\|^2
		+\|\nabla\partial_\tau n(\tau)\|^2
		\right)\,d\tau
		\leq
		C(N_0)(1+t)^{-\frac32}.
	\end{equation}
\end{lemma}

\begin{proof}
	Let $U=(n,\mathbf v)^T$. By Lemma~\ref{pL2} and H\"{o}lder's inequality,
	\begin{equation}\label{L3-source-L1}
		\|n(t)\mathbf v(t)\|_{L^1}
		\leq
		\|n(t)\|\|\mathbf v(t)\|
		\leq C(N_0)(1+t)^{-\frac32},
		\qquad t\geq0.
	\end{equation}

	For the low frequencies, the Fourier estimates give
	\begin{equation*}
		\|\Lambda P_l e^{tB}U_0\|
		\leq C(1+t)^{-\frac54}\|U_0\|_{L^1},
		\qquad
		\left\|
		\Lambda P_l e^{(t-s)B}
		\begin{pmatrix}
			\nabla\cdot f\\
			\mathbf 0
		\end{pmatrix}
		\right\|
		\leq
		C(1+t-s)^{-\frac74}\|f\|_{L^1}.
	\end{equation*}
	Hence, by the Duhamel formula and \eqref{L3-source-L1}, we have
	\begin{equation*}
		\|\Lambda U^l(t)\|
		\leq
		C(1+t)^{-\frac54}N_0
		+C(N_0)\int_{0}^t
		(1+t-s)^{-\frac74}(1+s)^{-\frac32}\,ds
		\leq C(N_0)(1+t)^{-\frac54}.
	\end{equation*}
	Since $\partial_t n^l=\Delta n^l+u_\infty\nabla\cdot\mathbf v^l
	+\nabla\cdot P_l(n\mathbf v)$, Bernstein's inequality and the
	boundedness of the multipliers $\phi(\xi)\xi$ and
	$\phi(\xi)\xi\otimes\xi$ from $L^1$ to $L^2$ imply
	\begin{equation}\label{L3-low-time}
		\|\partial_t n^l(t)\|
		+\|\nabla\partial_t n^l(t)\|
		\leq
		C\|\Lambda U^l(t)\|
		+C\|n(t)\mathbf v(t)\|_{L^1}
		\leq C(N_0)(1+t)^{-\frac54},
	\end{equation}
	and
	\begin{equation}\label{L3-low-gradient}
		\|\nabla n^l(t)\|
		\leq C\|\Lambda U^l(t)\|
		\leq C(N_0)(1+t)^{-\frac54}.
	\end{equation}

	We now show smallness of $\|n\|_{L^\infty}$. For $t\geq2$, we
	restart the heat-semigroup representation of
	$n_t-\Delta n=\nabla\cdot(u\mathbf v)$ at time $t/2$. With $p=7/2$, the
	heat-semigroup estimates $L^2\to L^\infty$ and $L^{7/2}\to L^\infty$ imply
	\begin{equation}\label{L3-heat-restart}
		\|n(t)\|_{L^\infty}
		\leq
		Ct^{-\frac34}\|n(t/2)\|
		+
		C\int_{t/2}^t
		(t-s)^{-\frac{13}{14}}
		\|u(s)\mathbf v(s)\|_{L^{7/2}}\,ds .
	\end{equation}
	Interpolating the $L^2$ decay in \eqref{L1e1} with the uniform
	$L^{p_0}$ bound in \eqref{L1-1}, and using $u\leq\bar u$ for $s\geq1$,
	gives
	\begin{equation*}
		\|u(s)\mathbf v(s)\|_{L^{7/2}}
		\leq \bar u\|\mathbf v(s)\|_{L^{7/2}}
		\leq C(N_0)(1+s)^{-\frac34\alpha},
	\end{equation*}
    where $\alpha:=(\frac{2}{7}-\frac{1}{p_0})/(\frac12-\frac{1}{p_0})$. Let $\gamma:=\frac34\alpha-\frac1{14}$.
	Since $\alpha>\frac17$ for $p_0>4$, we have
	$\gamma>0$. Substitution into
	\eqref{L3-heat-restart}, and using
	$\int_0^{t/2}\tau^{-13/14}\,d\tau=Ct^{1/14}$, yields
	\begin{equation}\label{L3-eventual-smallness}
		\|n(t)\|_{L^\infty}
		\leq C(N_0)(1+t)^{-\gamma},
		\qquad t\geq2.
	\end{equation}

	For High frequencies, differentiating the first equation of
	\eqref{rmodel-1} in time and using $\partial_t\mathbf v=\nabla n$, we
	obtain
	\begin{equation}\label{L3-wave}
		\partial_t^2n-\Delta\partial_tn-u_\infty\Delta n=\nabla\cdot\mathbf G,
	\end{equation}
    where we define $\mathbf G:=\partial_tn\,\mathbf v+n\nabla n .$
	We apply $P_h$ to \eqref{L3-wave} and test the result with
	$\partial_tn^h$ and with $n^h$:
	\begin{align*}
		\frac12\frac{d}{dt}\left(\|\partial_tn^h\|^2+u_\infty\|\nabla n^h\|^2\right)
		+\|\nabla\partial_tn^h\|^2
		&=-\int_{\mathbb R^3}\mathbf G^h\cdot\nabla\partial_tn^h\,dx,\\
		\frac{d}{dt}\left(\int_{\mathbb R^3}\partial_tn^h\,n^h\,dx
		+\frac12\|\nabla n^h\|^2\right)
		-\|\partial_tn^h\|^2+u_\infty\|\nabla n^h\|^2
		&=-\int_{\mathbb R^3}\mathbf G^h\cdot\nabla n^h\,dx .
	\end{align*}
	For $\eta>0$, define
	\begin{equation*}
		\mathcal H_h(t):=\|\partial_tn^h\|^2+u_\infty\|\nabla n^h\|^2
		+\eta\left(2\int_{\mathbb R^3}\partial_tn^h\,n^h\,dx+\|\nabla n^h\|^2\right).
	\end{equation*}
	Since the Fourier support of $f^h$ is separated from the origin,
	$\|f^h\|\leq C\|\nabla f^h\|$. Hence, for $\eta$ sufficiently small,
	the cross term is bounded by
	$\frac12\bigl(\|\partial_tn^h\|^2+\min\{1,u_\infty\}\|\nabla n^h\|^2\bigr)$,
	and the term $2\eta\|\partial_tn^h\|^2$ arising from the second
	identity is absorbed by $\frac12\|\nabla\partial_tn^h\|^2$. Adding twice
	the first identity to $2\eta$ times the second one and applying
	Young's inequality to the right-hand sides, then there are constants $c_h,C_h,\kappa>0$ such that
	\begin{equation*}
		c_h\left(\|\nabla n^h\|^2+\|\partial_tn^h\|^2\right)
		\leq\mathcal H_h
		\leq C_h\left(\|\nabla n^h\|^2+\|\partial_tn^h\|^2\right)
	\end{equation*}
	and
	\begin{equation}\label{HF-deriv-differential}
		\frac{d}{dt}\mathcal H_h(t)
		+\kappa\mathcal H_h(t)
		+\kappa\|\nabla\partial_t n^h(t)\|^2
		\leq
		C\left(\|\partial_tn\,\mathbf v\|^2+\|n\nabla n\|^2\right) .
	\end{equation}

	We now estimate the right-hand side of \eqref{HF-deriv-differential}.
	Write $\partial_t n=\partial_t n^h+\partial_t n^l$. By the
	Gagliardo--Nirenberg and Young inequalities and
	$\|\mathbf v\|_{L^4}^4\leq C_0^\theta$ from \eqref{L1-2},
	\begin{equation*}
		\|\partial_t n^h\,\mathbf v\|^2
		\leq
		C\|\partial_t n^h\|^{\frac12}
		\|\nabla\partial_t n^h\|^{\frac32}
		\|\mathbf v\|_{L^4}^2
		\leq
		\varepsilon\|\nabla\partial_t n^h\|^2
		+C_\varepsilon C_0^{2\theta}\|\partial_t n^h\|^2 .
	\end{equation*}
Since $P_l$ has compact Fourier support, Bernstein's inequality and \eqref{L3-low-time} give
	\begin{equation*}
		\|\partial_t n^l\,\mathbf v\|^2
		\leq
		C\|\partial_t n^l\|^2\|\mathbf v\|_{L^4}^2
		\leq C(N_0)(1+t)^{-\frac52}.
	\end{equation*}
	For the other nonlinear term, \eqref{L3-eventual-smallness} and
	\eqref{L3-low-gradient} yield
	\begin{equation*}
		\|n\nabla n\|^2
		\leq
		2\|n\|_{L^\infty}^2
		\left(\|\nabla n^h\|^2+\|\nabla n^l\|^2\right)
		\leq
		C(N_0)(1+t)^{-2\gamma}\|\nabla n^h\|^2
		+C(N_0)(1+t)^{-\frac52-2\gamma}.
	\end{equation*}
	We then choose $\varepsilon$ and $C_0$ sufficiently small, and at the same time
	$T_*\geq2$ large enough such that $C(N_0)(1+t)^{-2\gamma}\leq\frac{\kappa c_h}{4C}$
	for $t\geq T_*$. The terms containing $\|\nabla\partial_tn^h\|^2$,
	$\|\partial_tn^h\|^2$ and $\|\nabla n^h\|^2$ are absorbed by the
	left-hand side of \eqref{HF-deriv-differential}, and we obtain
	\begin{equation}\label{L3-HF-closed}
		\frac{d}{dt}\mathcal H_h(t)
		+\frac\kappa2\mathcal H_h(t)
		+\frac\kappa2\|\nabla\partial_t n^h(t)\|^2
		\leq C(N_0)(1+t)^{-\frac52},
		\qquad t\geq T_* .
	\end{equation}

	By \eqref{L1-2}, $\mathcal H_h(t)\leq CC_0^\theta$ for $t\geq1$ and
	$\int_1^{T_*}\|\nabla\partial_\tau n\|^2\,d\tau\leq CC_0^\theta$.
	Integrating \eqref{L3-HF-closed} over $[T_*,t]$ and using these bounds on
	$[1,T_*]$, we obtain
	\begin{equation}\label{L3-high-decay}
		\mathcal H_h(t)
		+\frac\kappa2\int_{T_*}^t
		e^{-\frac\kappa2(t-s)}
		\|\nabla\partial_s n^h(s)\|^2\,ds
		\leq C(N_0)(1+t)^{-\frac32},
	\end{equation}
    for all $t\geq1$. 
Here the integral is understood to be zero for $t<T_*$. In
	particular,
	\begin{equation}\label{L3-high-pointwise}
		\|\nabla n^h(t)\|
		+\|\partial_t n^h(t)\|
		\leq C(N_0)(1+t)^{-\frac34}.
	\end{equation}
As $u=n+u_\infty$ satisfies
	$0<u\leq\bar u$ for $t\geq1$, we have
	\begin{equation*}
		\|\mathbf F(t)\|
		\leq
		\|\nabla n(t)\|
		+\|u(t)\mathbf v(t)\|
		\leq
		\|\nabla n(t)\|
		+\bar u\|\mathbf v(t)\|.
	\end{equation*}
	Combining this with \eqref{L1e1}, \eqref{L3-low-time},
	\eqref{L3-low-gradient} and \eqref{L3-high-pointwise} proves
	\eqref{L3-1}.

	Finally, \eqref{L3-low-time} yields
	\begin{equation*}
		\int_1^t
		e^{-\frac\kappa2(t-s)}
		\left(
		\|\partial_s n^l(s)\|^2
		+\|\nabla\partial_s n^l(s)\|^2
		\right)\,ds
		\leq C(N_0)(1+t)^{-\frac52}.
	\end{equation*}
	For the high-frequency part, $\|\partial_sn^h(s)\|^2\leq
	c_h^{-1}\mathcal H_h(s)\leq C(N_0)(1+s)^{-\frac32}$, the integral of
	$\|\nabla\partial_sn^h\|^2$ over $[T_*,t]$ is controlled by
	\eqref{L3-high-decay}, and the integral over $[1,T_*]$ is bounded by$$e^{-\frac\kappa2(t-T_*)}\int_1^{T_*}\|\nabla\partial_\tau n\|^2\,d\tau
	\leq C(N_0)(1+t)^{-\frac32}.$$ Since
	$\partial_t n=\partial_t n^l+\partial_t n^h$, we obtain \eqref{L3-2}
	with $D_4=2/\kappa$.
\end{proof}
Lemma~\ref{pL3} gives the $L^2$ decay of $\partial_tn$ and $\mathbf F$.
Through the elliptic estimate for $\mathbf F$, this yields the $L^4$ decay
of $\mathbf F$. Furthermore, the damped equation $\partial_t\mathbf v+u\mathbf v=\mathbf F$
transfers it to $\mathbf v$, and $\nabla n=\mathbf F-u\mathbf v$ then gives
the $L^4$ decay of $\nabla n$ and the $L^\infty$ decay of $n$. We show these details through the following Lemma. 
\begin{lemma}\label{pL5}
	Under the hypotheses of Theorem~\ref{th2}, for all $t\geq2$,
	\begin{equation}\label{L5-2}
		\|(\mathbf{v}, \nabla n,\mathbf{F})(t)\|_{L^4}
		\leq C(N_0) (1+t)^{-\frac{3}{4}}
	\end{equation}
	and
	\begin{equation}\label{L5-1}
		\|n(t)\|_{L^\infty} \leq C(N_0) (1+t)^{-\frac{3}{4}}.
	\end{equation}
\end{lemma}
\begin{proof}
	By Lemmas~\ref{pL2} and~\ref{pL3}, for $t\geq1$,
	\begin{equation*}
		\|n(t)\|_{L^2}
		+\|\mathbf v(t)\|_{L^2}
		+\|\mathbf F(t)\|_{L^2}
		+\|\partial_t n(t)\|_{L^2}
		\leq C(N_0)(1+t)^{-\frac34}.
	\end{equation*}
	Since $\nabla\times\mathbf v=\mathbf0$, and
	\begin{equation*}
		\operatorname{div}\mathbf F=\partial_t n,
		\qquad
		\operatorname{curl}\mathbf F=\nabla n\times\mathbf v .
	\end{equation*}
	By identity
	$\nabla n=\mathbf F-u\mathbf v$ and $u\leq\bar u$, we have 
	\begin{equation}\label{L5-flux-gradient}
		\begin{aligned}
			\|\nabla\mathbf F(t)\|_{L^2}
			&\leq C\left(
			\|\partial_t n(t)\|_{L^2}
			+\|\nabla n(t)\|_{L^4}
			\|\mathbf v(t)\|_{L^4}\right)\\
			&\leq C\left(
			\|\partial_t n(t)\|_{L^2}
			+\|\mathbf v(t)\|_{L^4}
			\|\mathbf F(t)\|_{L^4}
			+\|\mathbf v(t)\|_{L^4}^2\right),
		\end{aligned}
	\end{equation}
  for $t\geq1$. Applying the Gagliardo--Nirenberg inequality that
	\begin{equation*}
		\|\mathbf F(t)\|_{L^4}
		\leq C
		\|\mathbf F(t)\|_{L^2}^{\frac14}
		\|\nabla\mathbf F(t)\|_{L^2}^{\frac34}.
	\end{equation*}
	Substituting this into \eqref{L5-flux-gradient} and applying Young's
	inequality to the product of $\|\mathbf v(t)\|_{L^4}$ and
	$\|\mathbf F(t)\|_{L^4}$ gives
	\begin{equation}\label{L5-X-closed}
		\|\nabla\mathbf F(t)\|_{L^2}
		\leq C\left(
		\|\partial_t n(t)\|_{L^2}
		+\|\mathbf v(t)\|_{L^4}^2
		+\|\mathbf v(t)\|_{L^4}^4
		\|\mathbf F(t)\|_{L^2}\right),
		\qquad t\geq1.
	\end{equation}
	Multiplying $\partial_t\mathbf v+u\mathbf v=\mathbf F$ by
	$\mathbf v|\mathbf v|^2$ and using $u\geq\underline u$ gives
	\begin{equation}\label{L5-v4-ode}
		\frac{d}{dt}\|\mathbf v(t)\|_{L^4}^4
		+c\|\mathbf v(t)\|_{L^4}^4
		\leq C\|\mathbf F(t)\|_{L^4}^4
		\leq C
		\|\mathbf F(t)\|_{L^2}
		\|\nabla\mathbf F(t)\|_{L^2}^3,
	\end{equation}
	where $c>0$. Inserting \eqref{L5-X-closed} into \eqref{L5-v4-ode}, we
	obtain
	\begin{equation*}
		\frac{d}{dt}\|\mathbf v(t)\|_{L^4}^4
		+c\|\mathbf v(t)\|_{L^4}^4
		\leq C
		\|\mathbf F(t)\|_{L^2}
		\|\partial_t n(t)\|_{L^2}^3+C
		\|\mathbf F(t)\|_{L^2}
		\|\mathbf v(t)\|_{L^4}^{6}+C
		\|\mathbf F(t)\|_{L^2}^{4}
		\|\mathbf v(t)\|_{L^4}^{12}.
	\end{equation*}
	Since $\|\mathbf F(t)\|_{L^2}\leq C(N_0)(1+t)^{-3/4}\to0$ as $t\to \infty$, and
	$\|\mathbf v(t)\|_{L^4}$ is uniformly bounded by \eqref{L1-2},
	we then fix the time $T_1\geq2$, such that for all $t\geq T_1$, we have
	\begin{equation*}
		C\|\mathbf F(t)\|_{L^2}
		\|\mathbf v(t)\|_{L^4}^{6}
		\leq \frac c4\|\mathbf v(t)\|_{L^4}^4,
		\qquad
		C\|\mathbf F(t)\|_{L^2}^{4}
		\|\mathbf v(t)\|_{L^4}^{12}
		\leq \frac c4\|\mathbf v(t)\|_{L^4}^4.
	\end{equation*}
	Moreover,
	$\|\mathbf F(t)\|_{L^2}\|\partial_t n(t)\|_{L^2}^3
	\leq C(N_0)(1+t)^{-3}$. Hence, 
	\begin{equation*}
		\frac{d}{dt}\|\mathbf v(t)\|_{L^4}^4
		+\frac c2\|\mathbf v(t)\|_{L^4}^4
		\leq C(N_0)(1+t)^{-3},
	\end{equation*}
	and Gronwall's inequality yields
	\begin{equation}\label{L5-v4-decay}
		\|\mathbf v(t)\|_{L^4}
		\leq C(N_0)(1+t)^{-\frac34},
	\end{equation}
    for all $t\geq T_1$. Substitution of \eqref{L5-v4-decay} into \eqref{L5-X-closed} gives
	$\|\nabla\mathbf F(t)\|_{L^2}\leq C(N_0)(1+t)^{-\frac34}$. Consequently, by the Gagliardo--Nirenberg inequality,
	$\|\mathbf F(t)\|_{L^4}\leq C(N_0)(1+t)^{-\frac34}$. Thus
	\begin{equation*}
		\|\nabla n(t)\|_{L^4}
		\leq \|\mathbf F(t)\|_{L^4}
		+\bar u\|\mathbf v(t)\|_{L^4}
		\leq C(N_0)(1+t)^{-\frac34}.
	\end{equation*}
	Finally, the Gagliardo--Nirenberg inequality and \eqref{L1e1} give
	\begin{equation*}
		\|n(t)\|_{L^\infty}
		\leq C
		\|n(t)\|_{L^2}^{\frac17}
		\|\nabla n(t)\|_{L^4}^{\frac67}
		\leq C(N_0)(1+t)^{-\frac34}.
	\end{equation*}
	This proves \eqref{L5-2} and \eqref{L5-1} for $t\geq T_1$. One the other hand, because \eqref{L1-2} bounds $\|\partial_tn\|_{L^2}$,
	$\|\mathbf F\|_{L^2}$ and $\|\mathbf v\|_{L^4}$ uniformly, we get 
	\eqref{L5-X-closed} bounds $\|\nabla\mathbf F\|_{L^2}$  for all $2\leq t\leq T_1$. The same
	chain of inequalities bounds $\|\mathbf F\|_{L^4}$, $\|\nabla n\|_{L^4}$
	and $\|n\|_{L^\infty}$. The estimates then follow on $[2,T_1]$ after
	enlarging $C(N_0)$.
\end{proof}
\rev{With Lemma~\ref{pL5}, we now prove the statement in
Remark~\ref{rem:no-smoothing}.}
\begin{proof}[\rev{Proof of Remark~\ref{rem:no-smoothing}}]
\rev{Due to $\partial_t\mathbf v+u\mathbf v=\mathbf F$, for $2\leq t_0<t$,
\begin{equation}\label{v-representation}
	\mathbf v(t)=\Theta(t_0,t)\,\mathbf v(t_0)
	+\int_{t_0}^t\Theta(s,t)\,\mathbf F(s)\,ds,
	\qquad
	\Theta(s,t):=\exp\Bigl(-\int_s^tu(\cdot,\tau)\,d\tau\Bigr).
\end{equation}
The bounds in Lemma~\ref{pL5} and its proof are uniform in $\delta$ (see Section~\ref{subsec:limit} for details), and
hence hold for the weak solution. Thus, $\mathbf F$ is bounded
in $H^1$, and $\nabla u$, $\mathbf F$ and $\mathbf v$ are bounded in $L^4$ on $[t_0,t]$, which gives
\[
e^{-\bar u(t-s)}\leq\Theta(s,t)\leq e^{-\underline u(t-s)},
\qquad
\|\nabla\Theta(s,t)\|_{L^4}
\leq\int_s^t\|\nabla u(\tau)\|_{L^4}\,d\tau\leq C(t-s).
\]
with $\underline u\leq u\leq\bar u$.
The upper bound for $\Theta(t_0,t)$ gives the exponential decay of the first
term in \eqref{v-representation}. Moreover,
\[
\|\nabla(\Theta(s,t)\mathbf F(s))\|_{L^2}
\leq\|\nabla\mathbf F(s)\|_{L^2}
+\|\nabla\Theta(s,t)\|_{L^4}\|\mathbf F(s)\|_{L^4}
\leq C(1+t-s),
\]
so that the integral in \eqref{v-representation} belongs to $H^1$. Finally,
$\Theta(t_0,t)^{\pm1}$ is bounded with gradient in $L^4$, and
$\mathbf v(t_0),\mathbf v(t)\in L^4$. Therefore, by \eqref{v-representation},
$\nabla\mathbf v(t)\in L^2$ if and only if
$\nabla\mathbf v(t_0)\in L^2$.}
\end{proof}

In Lemma~\ref{pL3}, the low-frequency parts of $\nabla n$ and
$\partial_tn$ already decay at the rate $(1+t)^{-\frac54}$, see
\eqref{L3-low-time} and \eqref{L3-low-gradient}, whereas the
high-frequency part was only shown to decay at the rate
$(1+t)^{-\frac34}$. With the bounds of Lemma~\ref{pL5}, the nonlinear
terms in \eqref{HF-deriv-differential} decay faster, and the
high-frequency part attains the same rate $(1+t)^{-\frac54}$. With the help of elliptic estimate for $\mathbf F$ this rate is then transferred to
$\nabla\mathbf F$.

\begin{lemma}\label{pL7}
	Assume the notations and hypotheses of Theorem~\ref{th2}. Then, for
	$t\geq T_1$,
	\begin{equation}\label{L7-1}
		\|\nabla n(t)\|_{L^2}
		+\|\partial_t n(t)\|_{L^2}
		\leq C(N_0)(1+t)^{-\frac54},
	\end{equation}
	and
	\begin{equation}\label{L7-flux}
		\|\nabla\mathbf F(t)\|_{L^2}
		\leq C(N_0)(1+t)^{-\frac{5}{4}}.
	\end{equation}
\end{lemma}

\begin{proof}
	By Lemmas~\ref{pL2}, \ref{pL3} and~\ref{pL5}, we already have
	\begin{equation}\label{L7-input}
		\begin{aligned}
			&\|n(t)\|_{L^2}
			+\|\mathbf v(t)\|_{L^2}
			+\|\nabla n(t)\|_{L^2}
			+\|\partial_t n(t)\|_{L^2}\\
			&\qquad
			+\|n(t)\|_{L^\infty}
			+\|\mathbf v(t)\|_{L^4}
			+\|\mathbf F(t)\|_{L^4}
			\leq C(N_0)(1+t)^{-\frac34},
			\qquad t\geq T_1 .
		\end{aligned}
	\end{equation}
	For the low-frequency part, \eqref{L3-low-time} and
	\eqref{L3-low-gradient} give
	\begin{equation}\label{L7-low-time-derivative}
		\|\nabla n^l(t)\|_{L^2}
		+\|\partial_t n^l(t)\|_{L^2}
		+\|\nabla\partial_t n^l(t)\|_{L^2}
		\leq C(N_0)(1+t)^{-\frac54}.
	\end{equation}

	We next estimate the high-frequency part. Let $\mathcal H_h$ be the
	functional defined in the proof of Lemma~\ref{pL3}. By
	\eqref{HF-deriv-differential},
	\begin{equation}\label{L7-high-frequency-energy-estimate}
		\frac{d}{dt}\mathcal H_h(t)
		+\kappa\mathcal H_h(t)
		+\kappa\|\nabla\partial_t n^h(t)\|_{L^2}^2
		\leq C\left(
		\|\partial_t n(t)\mathbf v(t)\|_{L^2}^2
		+\|n(t)\nabla n(t)\|_{L^2}^2
		\right).
	\end{equation}
	We estimate the two terms on the right-hand side. By \eqref{L7-input},
	\begin{equation*}
		\|n(t)\nabla n(t)\|_{L^2}^2
		\leq
		\|n(t)\|_{L^\infty}^2\|\nabla n(t)\|_{L^2}^2
		\leq C(N_0)(1+t)^{-3}.
	\end{equation*}
	For the other term, the Gagliardo--Nirenberg inequality gives
	\begin{equation*}
		\|\partial_t n(t)\mathbf v(t)\|_{L^2}^2
		\leq
		C\|\partial_t n(t)\|_{L^2}^{\frac12}
		\|\nabla\partial_t n(t)\|_{L^2}^{\frac32}
		\|\mathbf v(t)\|_{L^4}^2.
	\end{equation*}
	Using
	$\|\nabla\partial_t n(t)\|_{L^2}
	\leq\|\nabla\partial_t n^h(t)\|_{L^2}+\|\nabla\partial_t n^l(t)\|_{L^2}$,
	 \eqref{L7-low-time-derivative} and
	\eqref{L7-input}, we obtain
	\begin{equation*}
		\|\partial_t n(t)\mathbf v(t)\|_{L^2}^2
		\leq
		\delta_1\|\nabla\partial_t n^h(t)\|_{L^2}^2
		+C_{\delta_1}(N_0)(1+t)^{-3},
	\end{equation*}
    for every $\delta_1>0$. Indeed, the term containing $\|\nabla\partial_t n^h\|_{L^2}^{3/2}$ is
	absorbed by Young's inequality, leaving
	$C\|\partial_tn\|_{L^2}^2\|\mathbf v\|_{L^4}^8\leq C(N_0)(1+t)^{-\frac{15}2}$,
	and the remaining low-frequency contribution decays like
	$(1+t)^{-15/4}$. Choosing $\delta_1$ sufficiently small in
	\eqref{L7-high-frequency-energy-estimate}, we conclude that
	\begin{equation}\label{L7-high-frequency-damped}
		\frac{d}{dt}\mathcal H_h(t)+\kappa\mathcal H_h(t)
		\leq C(N_0)(1+t)^{-3},
		\qquad t\geq T_1.
	\end{equation}
	By \eqref{L1-2}, one gets $\mathcal H_h(T_1)\leq CC_0^\theta$. Integrating
	\eqref{L7-high-frequency-damped} over $[T_1,t]$ and using the
	equivalence of $\mathcal H_h$ with
	$\|\partial_tn^h\|_{L^2}^2+\|\nabla n^h\|_{L^2}^2$ yields
	\begin{equation}\label{L7-high-frequency-decay}
		\|\partial_t n^h(t)\|_{L^2}
		+\|\nabla n^h(t)\|_{L^2}
		\leq C(N_0)(1+t)^{-\frac32}.
	\end{equation}
	Combining \eqref{L7-low-time-derivative} and
	\eqref{L7-high-frequency-decay} proves \eqref{L7-1}.

	Finally, since $\|\nabla n(t)\|_{L^4}\leq C(N_0)(1+t)^{-\frac34}$ by
	\eqref{L5-2}, the first inequality in
	\eqref{L5-flux-gradient} gives
	\begin{equation*}
		\|\nabla\mathbf F(t)\|_{L^2}
		\leq C\left(
		\|\partial_t n(t)\|_{L^2}
		+\|\nabla n(t)\|_{L^4}\|\mathbf v(t)\|_{L^4}
		\right)\leq C(N_0)(1+t)^{-\frac54}.
	\end{equation*}
	This proves \eqref{L7-flux}.
\end{proof}
Using the first-order rates of Lemma~\ref{pL7}, we next extend the $L^2$
decay to $L^r$. The resulting rates are of heat type and serve as input for
Lemma~\ref{lem:sharp-upper}, where the decay rates are improved to $\beta_r$.
\begin{lemma}\label{LR}
	Assume the notations and hypotheses of Theorem~\ref{th2}. Then,
	for all $t\geq1$,
	\begin{equation*}
		\|\mathbf v(t)\|_{L^p}
		\leq C(N_0)(1+t)^{-\frac32(1-\frac1p)},
		\qquad 2\leq p\leq p_0,
	\end{equation*}
	and
	\begin{equation*}
		\|n(t)\|_{L^r}
		\leq C(N_0)(1+t)^{-\frac32(1-\frac1r)},
		\qquad 2\leq r\leq\infty .
	\end{equation*}
\end{lemma}

\begin{proof}
	It suffices to consider $t\geq T_1$. Indeed, on $[1,T_1]$ both norms are
	bounded uniformly after enlarging $C(N_0)$, by \eqref{L1-1} for $\mathbf v$ and by \eqref{L1e1}
	together with $\underline u\leq u\leq\bar u$ for $n$.

	From the identity $\partial_t\mathbf v+(n+u_\infty)\mathbf v=\mathbf F$
	and the lower bound $n+u_\infty=u\geq\underline u>0$, multiplication by
	$\mathbf v|\mathbf v|^{p_0-2}$ gives
	\begin{equation*}
		\frac{1}{p_0}\frac{d}{dt}
		\|\mathbf v(t)\|_{L^{p_0}}^{p_0}
		+\int_{\mathbb R^3}u|\mathbf v|^{p_0}\,dx
		=
		\int_{\mathbb R^3}
		\mathbf F\cdot\mathbf v|\mathbf v|^{p_0-2}\,dx .
	\end{equation*}
	By H\"{o}lder's and Young's inequalities,
	\begin{equation*}
		\int_{\mathbb R^3}
		|\mathbf F||\mathbf v|^{p_0-1}\,dx
		\leq
		\|\mathbf F\|_{L^{p_0}}
		\|\mathbf v\|_{L^{p_0}}^{p_0-1}\leq
		\frac{\underline u}{2}
		\|\mathbf v\|_{L^{p_0}}^{p_0}
		+C_{\underline u,p_0}
		\|\mathbf F\|_{L^{p_0}}^{p_0}.
	\end{equation*}
	Hence
	\begin{equation}\label{vp0t3-corrected}
		\frac{d}{dt}\|\mathbf v(t)\|_{L^{p_0}}^{p_0}
		+c\|\mathbf v(t)\|_{L^{p_0}}^{p_0}
		\leq C\|\mathbf F(t)\|_{L^{p_0}}^{p_0},
	\end{equation}
	where $c=\frac{p_0\underline u}{2}>0$. For $4<p_0<6$, the
	Gagliardo--Nirenberg inequality yields
	\begin{equation*}
		\|\mathbf F(t)\|_{L^{p_0}}^{p_0}
		\leq
		C\|\mathbf F(t)\|^{\frac{6-p_0}{2}}
		\|\nabla\mathbf F(t)\|^{\frac{3p_0-6}{2}}.
	\end{equation*}
	Using \eqref{L3-1} and \eqref{L7-flux}, we obtain
	\begin{equation}\label{F-p0-decay}
		\|\mathbf F(t)\|_{L^{p_0}}^{p_0}
		\leq C(N_0)
		(1+t)^{-\frac34\cdot\frac{6-p_0}{2}}
		(1+t)^{-\frac54\cdot\frac{3p_0-6}{2}}
		= C(N_0)(1+t)^{-\frac32(p_0-1)}.
	\end{equation}
	For $t\geq T_1$, integrating \eqref{vp0t3-corrected} from $T_1$ to
	$t$ gives
	\begin{equation}\label{vp01-corrected}
		\|\mathbf v(t)\|_{L^{p_0}}^{p_0}
		\leq
		e^{-c(t-T_1)}
		\|\mathbf v(T_1)\|_{L^{p_0}}^{p_0}+
		C\int_{T_1}^t
		e^{-c(t-\tau)}
		\|\mathbf F(\tau)\|_{L^{p_0}}^{p_0}\,d\tau .
	\end{equation}
	For every $\alpha>0$, dividing the integral into $[T_1,t/2]$ and
	$[t/2,t]$ yields
	\begin{equation}\label{exponential-convolution}
		\int_{T_1}^t
		e^{-c(t-\tau)}(1+\tau)^{-\alpha}\,d\tau
		\leq C_\alpha(1+t)^{-\alpha}.
	\end{equation}
	Applying \eqref{F-p0-decay} and \eqref{exponential-convolution} to
	\eqref{vp01-corrected}, and using \eqref{L1-1} for
	$\|\mathbf v(T_1)\|_{L^{p_0}}$, we obtain
	\begin{equation}\label{vp0-final-root}
		\|\mathbf v(t)\|_{L^{p_0}}
		\leq C(N_0)
		(1+t)^{-\frac32(1-\frac1{p_0})}.
	\end{equation}
	For $2\leq p\leq p_0$, let $\theta\in[0,1]$ satisfy
	$\frac1p=\frac{\theta}{2}+\frac{1-\theta}{p_0}$. Interpolating between
	\eqref{L1e1} and \eqref{vp0-final-root}, we get
	\begin{equation*}
		\|\mathbf v(t)\|_{L^p}
		\leq
		\|\mathbf v(t)\|^\theta
		\|\mathbf v(t)\|_{L^{p_0}}^{1-\theta}\leq
		C(N_0)
		(1+t)^{-\frac32(1-\frac1p)}.
	\end{equation*}
	Furthermore, by \eqref{L3-1}, \eqref{L7-flux} and the
	Gagliardo--Nirenberg inequality,
	\begin{equation*}
		\|\mathbf F(t)\|_{L^4}
		\leq
		C\|\mathbf F(t)\|_{L^2}^{\frac14}
		\|\nabla\mathbf F(t)\|_{L^2}^{\frac34}\leq C(N_0)(1+t)^{-\frac98}.
	\end{equation*}
	Inserting this bound into \eqref{L5-v4-ode} and arguing as in the
	proof of Lemma~\ref{pL5}, we obtain
	\begin{equation}\label{eq:lr-v4-improved}
		\|\mathbf v(t)\|_{L^4}
		\leq C(N_0)(1+t)^{-\frac98}.
	\end{equation}
	It follows from $\nabla n=\mathbf F-u\mathbf v$ that
	\begin{equation}\label{eq:lr-gradn-improved}
		\|\nabla n(t)\|_{L^4}
		\leq
		\|\mathbf F(t)\|_{L^4}
		+\bar u\|\mathbf v(t)\|_{L^4}
		\leq C(N_0)(1+t)^{-\frac98}.
	\end{equation}

	We next estimate the high-frequency effective flux. Since
	$\operatorname{div}\mathbf F^h=\partial_t n^h$ and
	$\operatorname{curl}\mathbf F^h=P_h(\nabla n\times\mathbf v)$,
	\eqref{L7-high-frequency-decay}, \eqref{eq:lr-v4-improved} and
	\eqref{eq:lr-gradn-improved} give
	\begin{equation*}
		\|\nabla\mathbf F^h(t)\|_{L^2}
		\leq C\left(
		\|\partial_t n^h(t)\|_{L^2}
		+\|\nabla n(t)\|_{L^4}\|\mathbf v(t)\|_{L^4}
		\right)\leq C(N_0)(1+t)^{-\frac32}.
	\end{equation*}
	Since $\|\mathbf F^h\|_{L^2}\leq C\|\nabla\mathbf F^h\|_{L^2}$, the
	Gagliardo--Nirenberg inequality yields
	\begin{equation}\label{eq:lr-Fh4}
		\|\mathbf F^h(t)\|_{L^4}
		\leq
		C\|\mathbf F^h(t)\|_{L^2}^{\frac14}
		\|\nabla\mathbf F^h(t)\|_{L^2}^{\frac34}
		\leq C\|\nabla\mathbf F^h(t)\|_{L^2}
		\leq C(N_0)(1+t)^{-\frac32}.
	\end{equation}
	Define the high-frequency commutator
	$\mathbf C_h:=P_h(n\mathbf v)-n\mathbf v^h$. Applying $P_h$ to the
	velocity equation gives
	\begin{equation*}
		\partial_t\mathbf v^h+u\mathbf v^h
		=\mathbf F^h-\mathbf C_h .
	\end{equation*}
	Since $P_h$ is bounded on $L^4$, we have
	\begin{equation}\label{eq:lr-commutator}
		\|\mathbf C_h(t)\|_{L^4}
		\leq C\|n(t)\mathbf v(t)\|_{L^4}
		+\|n(t)\mathbf v^h(t)\|_{L^4}
		\leq C\|n(t)\|_{L^\infty}
		\left(
		\|\mathbf v(t)\|_{L^4}
		+\|\mathbf v^h(t)\|_{L^4}
		\right).
	\end{equation}
	Set $Z_h(t):=\|\mathbf v^h(t)\|_{L^4}^4$. Testing the high-frequency
	velocity equation by $\mathbf v^h|\mathbf v^h|^2$ and using
	$u\geq\underline u$ and Young's inequality gives
	\begin{equation*}
		\frac{d}{dt}Z_h(t)+cZ_h(t)
		\leq
		C\|\mathbf F^h(t)\|_{L^4}^4
		+C\|\mathbf C_h(t)\|_{L^4}^4 .
	\end{equation*}
	By \eqref{L5-1}, \eqref{eq:lr-v4-improved} and \eqref{eq:lr-commutator},
	\begin{equation*}
		\|\mathbf C_h(t)\|_{L^4}^4
		\leq
		C(N_0)(1+t)^{-\frac{15}{2}}
		+C(N_0)(1+t)^{-3}Z_h(t).
	\end{equation*}
	Enlarging $T_1$, so that $C(N_0)(1+t)^{-3}\leq\frac c2$
	for all $t\geq T_1$, and using \eqref{eq:lr-Fh4}, we obtain
	\begin{equation*}
		\frac{d}{dt}Z_h(t)+\frac c2Z_h(t)
		\leq
		C(N_0)(1+t)^{-6}
		+C(N_0)(1+t)^{-\frac{15}{2}}
		\leq C(N_0)(1+t)^{-6},
		\qquad t\geq T_1 .
	\end{equation*}
	Therefore
	\begin{equation}\label{eq:lr-vh4}
		\|\mathbf v^h(t)\|_{L^4}
		\leq C(N_0)(1+t)^{-\frac32},
		\qquad t\geq T_1.
	\end{equation}
	Since $\nabla n^h=\mathbf F^h-u_\infty\mathbf v^h-P_h(n\mathbf v)$ and
	\begin{equation*}
		\|P_h(n\mathbf v)(t)\|_{L^4}
		\leq C\|n(t)\|_{L^\infty}\|\mathbf v(t)\|_{L^4}
		\leq C(N_0)(1+t)^{-\frac{15}{8}},
	\end{equation*}
	we obtain, by \eqref{eq:lr-Fh4} and \eqref{eq:lr-vh4},
	\begin{equation}\label{eq:lr-gradhn}
		\|\nabla n^h(t)\|_{L^4}
		\leq C(N_0)(1+t)^{-\frac32}.
	\end{equation}
	Since the Fourier support of $n^h$ is separated from the origin,
	the multiplier $\psi(\xi)\xi/|\xi|^2$, where $\psi$ is smooth, vanishes
	near the origin and equals $1$ on the Fourier support of $n^h$, is
	bounded on $L^4$, so that
	$\|n^h(t)\|_{L^4}\leq C\|\nabla n^h(t)\|_{L^4}$. Since
	$W^{1,4}(\mathbb R^3)\hookrightarrow L^\infty(\mathbb R^3)$,
	\eqref{eq:lr-gradhn} gives
	\begin{equation}\label{eq:lr-nh-infinity}
		\|n^h(t)\|_{L^\infty}
		\leq C(N_0)(1+t)^{-\frac32}.
	\end{equation}

	For the low-frequency component, by the low-frequency Duhamel formula,
	the estimate
	$\bigl\|P_le^{\tau B}(\nabla\cdot f,\mathbf 0)^T\bigr\|_{L^\infty}
	\leq C(1+\tau)^{-2}\|f\|_{L^1}$ and
	\eqref{L3-source-L1} give
	\begin{equation}\label{eq:lr-nl-infinity}
		\begin{aligned}
			\|n^l(t)\|_{L^\infty}
			&\leq \|P_le^{tB}U_0\|_{L^\infty}
			+\int_0^t\left\|
			P_le^{(t-s)B}
			\begin{pmatrix}
				\nabla\cdot(n\mathbf v)(s)\\
				\mathbf 0
			\end{pmatrix}
			\right\|_{L^\infty}ds\\
			&\leq C(1+t)^{-\frac32}\|U_0\|_{L^1}
			+C\int_0^t
			(1+t-s)^{-2}(1+s)^{-\frac32}\,ds\\
			&\leq C(N_0)(1+t)^{-\frac32}.
		\end{aligned}
	\end{equation}
	Combining \eqref{eq:lr-nh-infinity} and \eqref{eq:lr-nl-infinity}, we
	conclude that
	\begin{equation}\label{eq:lr-n-infinity}
		\|n(t)\|_{L^\infty}
		\leq C(N_0)(1+t)^{-\frac32}.
	\end{equation}
	Finally, interpolation between \eqref{L1e1} and \eqref{eq:lr-n-infinity}
	gives
	\begin{equation*}
		\|n(t)\|_{L^r}
		\leq
		\|n(t)\|_{L^2}^{\frac2r}
		\|n(t)\|_{L^\infty}^{1-\frac2r}\leq
		C(N_0)(1+t)^{-\frac34\cdot\frac2r}
		(1+t)^{-\frac32\left(1-\frac2r\right)}
		=
		C(N_0)(1+t)^{-\frac32\left(1-\frac1r\right)},
	\end{equation*}
	for $2\leq r\leq\infty$. This completes the proof of
	Lemma~\ref{LR}.
\end{proof}
The rates of Lemma~\ref{LR} are of heat type. To obtain the diffusion-wave
rate $\beta_r$, we first show that the nonlinear part of the low-frequency
Duhamel formula,
\begin{equation}\label{L9-remainder}
	R(t)=(R_n,R_{\mathbf v})^T
	:=\int_0^t P_le^{(t-s)B}
	\begin{pmatrix}
		\nabla\cdot(n\mathbf v)(s)\\
		\mathbf 0
	\end{pmatrix}
	ds
	=\int_0^t\mathcal K_{\rm div}(t-s)(n\mathbf v)(s)\,ds,
\end{equation}
decays faster than $(1+t)^{-\beta_r}$. Hence
$U^l(t)=P_le^{tB}U_0+R(t)$ is governed by its linear part.

\begin{lemma}\label{lem:shell-remainder}
	Under the hypotheses of Theorem~\ref{th2}, for every
	$2\leq r\leq\infty$,
	\begin{equation}\label{wave-shell-remainder-final}
		\|R(t)\|_{L^r}
		\leq C_r(N_0)(1+t)^{-\beta_r-\frac14},
		\qquad t\geq1 .
	\end{equation}
\end{lemma}

\begin{proof}
	By Proposition~\ref{lem:wave-shell-kernel} and Young's inequality,
	for $1\leq p\leq r\leq\infty$,
	\begin{equation}\label{wave-shell-Lp-Lr-corrected}
		\|\mathcal K_{\rm div}(\tau)f\|_{L^r}
		\leq
		C(1+\tau)^{-\frac52\left(\frac1p-\frac1r\right)}
		\|f\|_{L^p}.
	\end{equation}
	For $1\leq t\leq4$, \eqref{wave-shell-Lp-Lr-corrected} with $p=1$ and
	\eqref{L3-source-L1} give $\|R(t)\|_{L^r}\leq C(N_0)$. For $t\geq4$, fix
	$r\in[2,\infty]$ and set
	\[
	d_r:=\frac52\left(1-\frac1r\right),
	\qquad
	p_r:=\min\{r,p_0\},
	\qquad
	\theta_r:=\frac52\left(\frac1{p_r}-\frac1r\right).
	\]
	Split $R(t)=R_1(t)+R_2(t)+R_3(t)$ that
	\[
	\begin{aligned}
		R_1(t)&:=\int_0^{t/2}\mathcal K_{\rm div}(t-s)
		(n\mathbf v)(s)\,ds,\\
		R_2(t)&:=\int_{t/2}^{t-t^{1/2}}\mathcal K_{\rm div}(t-s)
		(n\mathbf v)(s)\,ds,\\
		R_3(t)&:=\int_{t-t^{1/2}}^t\mathcal K_{\rm div}(t-s)
		(n\mathbf v)(s)\,ds .
	\end{aligned}
	\]
	For the first part, \eqref{wave-shell-Lp-Lr-corrected} with $p=1$ and
	\eqref{L3-source-L1} give
	\begin{equation}\label{R1-wave-shell}
		\|R_1(t)\|_{L^r}
		\leq
		C(1+t)^{-d_r}
		\int_0^{t/2}(1+s)^{-\frac32}\,ds\leq
		C(N_0)(1+t)^{-d_r}.
	\end{equation}
	In the second part, because $t-s\geq t^{1/2}$ and $d_r\geq\frac54>1$, we have
	\begin{equation}\label{R2-wave-shell}
		\|R_2(t)\|_{L^r}
		\leq
		C(N_0)(1+t)^{-\frac32}
		\int_{t^{1/2}}^{t/2}(1+\tau)^{-d_r}\,d\tau
		\leq C(N_0)(1+t)^{-\left(1+\frac12d_r\right)}.
	\end{equation}
	In the short interval $t-t^{1/2}\leq s\leq t$, we use
	\eqref{wave-shell-Lp-Lr-corrected} with $p=p_r$. Since $s\geq t/2$,
	Lemma~\ref{LR} gives
	\[
	\|n(s)\mathbf v(s)\|_{L^{p_r}}\leq
	\|n(s)\|_{L^\infty}
	\|\mathbf v(s)\|_{L^{p_r}}
	\leq
	C(N_0)(1+t)^{-3+\frac{3}{2p_r}}.
	\]
	Since $0\leq\theta_r\leq\frac{5}{2p_0}<1$ with $p_0>4$, so that
	$\int_0^{t^{1/2}}(1+\tau)^{-\theta_r}\,d\tau
	\leq C(1+t)^{\frac{1-\theta_r}2}$, which gives
	\begin{equation}\label{R3-wave-shell}
		\|R_3(t)\|_{L^r}
		\leq
		C(N_0)(1+t)^{-\sigma_r}
		\int_0^{t^{1/2}}(1+\tau)^{-\theta_r}\,d\tau\leq
		C(N_0)(1+t)^{-\kappa_r},
	\end{equation}
	with
	\[
	\kappa_r=
	\begin{cases}
		\displaystyle
		\frac52-\frac{3}{2r},
		&2\leq r\leq p_0,\\[8pt]
		\displaystyle
		\frac52-\frac{1}{4p_0}-\frac{5}{4r},
		&r>p_0.
	\end{cases}
	\]
	Since
	$\min\{d_r-\beta_r,\,1+\frac12d_r-\beta_r,\,\kappa_r-\beta_r\}\geq\frac14$, the combination of
	\eqref{R1-wave-shell},\eqref{R2-wave-shell} and \eqref{R3-wave-shell} prove
	\eqref{wave-shell-remainder-final}.
\end{proof}

With Lemma~\ref{lem:shell-remainder}, the upper bounds can be improved to
the rate $\beta_r$. For low frequencies, the linear part is bounded by
the kernel $K_0$ of Proposition~\ref{lem:wave-shell-kernel}, and the
nonlinear part by \eqref{wave-shell-remainder-final}. While high-frequency part decays like $(1+t)^{-\frac94}$.

\begin{lemma}\label{lem:sharp-upper}
	Under the hypotheses of Theorem~\ref{th2}, for all $t\geq1$,
	\begin{equation}\label{sharp-upper}
		\begin{aligned}
			\|n(t)\|_{L^r}&\leq C(N_0)(1+t)^{-\beta_r},
			&&2\leq r\leq\infty,\\
			\|\mathbf v(t)\|_{L^p}&\leq C(N_0)(1+t)^{-\beta_p},
			&&2\leq p\leq p_0,
		\end{aligned}
	\end{equation}
	with $\beta_r$ as in Theorem~\ref{th2}.
\end{lemma}

\begin{proof}
	In $[1,T_1]$ both norms are bounded uniformly, by \eqref{L1-1},
	\eqref{L1e1} and $\underline u\leq u\leq\bar u$. Hence it suffices to
	consider $t\geq T_1$, where we may also assume $T_1\geq4$.

	For low frequencies, by Duhamel's formula,
	$P_lU(t)=P_le^{tB}U_0+R(t)$. Young's inequality and
	\eqref{wave-shell-kernel-Lr} give
	$\|P_le^{tB}U_0\|_{L^r}\leq\|K_0(t)\|_{L^r}\|U_0\|_{L^1}
	\leq C(1+t)^{-\beta_r}N_0$. Together with
	\eqref{wave-shell-remainder-final}, yields
	\begin{equation}\label{sharp-low}
		\|n^l(t)\|_{L^r}+\|\mathbf v^l(t)\|_{L^r}
		\leq C(N_0)(1+t)^{-\beta_r},
		\qquad 2\leq r\leq\infty .
	\end{equation}

	For high frequencies, by \eqref{HF-deriv-differential},
	\begin{equation*}
		\frac{d}{dt}\mathcal H_h+\kappa\mathcal H_h
		+\kappa\|\nabla\partial_tn^h\|^2
		\leq C\left(\|\partial_tn\,\mathbf v\|^2+\|n\nabla n\|^2\right).
	\end{equation*}
	It follows from \eqref{eq:lr-n-infinity} and \eqref{L7-1} that
	$\|n\nabla n\|^2\leq\|n\|_{L^\infty}^2\|\nabla n\|^2
	\leq C(N_0)(1+t)^{-\frac{11}2}$. Furthermore, by Bernstein's inequality,
	\eqref{L3-low-time} and \eqref{eq:lr-v4-improved}, we obtain
	$\|\partial_tn^l\mathbf v\|^2
	\leq C\|\partial_tn^l\|^2\|\mathbf v\|_{L^4}^2
	\leq C(N_0)(1+t)^{-\frac{19}4}$. We then Apply the Gagliardo--Nirenberg and Young
	inequalities and \eqref{eq:lr-v4-improved} to obtain 
	\begin{equation*}
		\|\partial_tn^h\mathbf v\|^2
		\leq C\|\partial_tn^h\|^{\frac12}\|\nabla\partial_tn^h\|^{\frac32}
		\|\mathbf v\|_{L^4}^2
		\leq\frac\kappa{4C}\|\nabla\partial_tn^h\|^2
		+C(N_0)(1+t)^{-9}\mathcal H_h .
	\end{equation*}
	Enlarging $T_1$ to get
	\begin{equation*}
		\frac{d}{dt}\mathcal H_h+\frac\kappa2\mathcal H_h
		\leq C(N_0)(1+t)^{-\frac{19}4},
		\qquad t\geq T_1,
	\end{equation*}
	and therefore, since $\mathcal H_h(T_1)\leq CC_0^\theta$,
	\begin{equation}\label{sharp-high-time}
		\|\partial_tn^h(t)\|+\|\nabla n^h(t)\|
		\leq C(N_0)(1+t)^{-\frac{19}8},
		\qquad t\geq T_1 .
	\end{equation}

	Since
	$\operatorname{div}\mathbf F^h=\partial_tn^h$ and
	$\operatorname{curl}\mathbf F^h=P_h(\nabla n\times\mathbf v)$, these combine with
	\eqref{sharp-high-time}, \eqref{eq:lr-v4-improved} and
	\eqref{eq:lr-gradn-improved} give
	\begin{equation*}
		\|\nabla\mathbf F^h(t)\|
		\leq C\left(\|\partial_tn^h(t)\|
		+\|\nabla n(t)\|_{L^4}\|\mathbf v(t)\|_{L^4}\right)
		\leq C(N_0)(1+t)^{-\frac94}.
	\end{equation*}
	Since $\|\mathbf F^h\|\leq C\|\nabla\mathbf F^h\|$, Sobolev's inequality
	yields
	\begin{equation}\label{sharp-Fh}
		\|\mathbf F^h(t)\|_{L^q}\leq C\|\nabla\mathbf F^h(t)\|
		\leq C(N_0)(1+t)^{-\frac94},
		\qquad 2\leq q\leq6 .
	\end{equation}
	Let $2\leq q\leq p_0$. Testing
	$\partial_t\mathbf v^h+u\mathbf v^h=\mathbf F^h-\mathbf C_h$ by
	$\mathbf v^h|\mathbf v^h|^{q-2}$, and using $u\geq\underline u$ and
	H\"older's inequality, we obtain, with
	$Y_q(t):=\|\mathbf v^h(t)\|_{L^q}$,
	\begin{equation*}
		\frac{d}{dt}Y_q+\underline uY_q
		\leq\|\mathbf F^h\|_{L^q}+\|\mathbf C_h\|_{L^q}.
	\end{equation*}
	Since $P_h$ is bounded on $L^q$, Lemma~\ref{LR} gives
	\begin{equation*}
		\|\mathbf C_h\|_{L^q}
		\leq C\|n\|_{L^\infty}\left(\|\mathbf v\|_{L^q}+Y_q\right)
		\leq C(N_0)(1+t)^{-3+\frac3{2q}}+C(N_0)(1+t)^{-\frac32}Y_q .
	\end{equation*}
	Because of $3-\frac3{2q}\geq\frac94$, enlarging $T_1$ such that
	$C(N_0)(1+t)^{-3/2}\leq\underline u/2$ for $t\geq T_1$, and using
	\eqref{sharp-Fh} and the bound on $Y_q(T_1)$ from \eqref{L1-1}, we get
	\begin{equation}\label{sharp-vh}
		\|\mathbf v^h(t)\|_{L^q}\leq C(N_0)(1+t)^{-\frac94},
		\qquad 2\leq q\leq p_0,\ t\geq T_1 .
	\end{equation}

	Since
	$\nabla n^h=\mathbf F^h-u_\infty\mathbf v^h-P_h(n\mathbf v)$ and
	$\|P_h(n\mathbf v)\|_{L^4}\leq C\|n\|_{L^\infty}\|\mathbf v\|_{L^4}
	\leq C(N_0)(1+t)^{-\frac{21}8}$, \eqref{sharp-Fh} and \eqref{sharp-vh}
	give $\|\nabla n^h(t)\|_{L^4}\leq C(N_0)(1+t)^{-\frac94}$. As in the
	proof of Lemma~\ref{LR}, we have
	$\|n^h\|_{L^\infty}\leq C\|\nabla n^h\|_{L^4}$, and
	$\|n^h\|\leq C\|\nabla n^h\|$. With \eqref{sharp-high-time} and
	interpolation, one goes
	\begin{equation}\label{sharp-nh}
		\|n^h(t)\|_{L^r}\leq C(N_0)(1+t)^{-\frac94},
		\qquad 2\leq r\leq\infty,\ t\geq T_1 .
	\end{equation}

	Since $\beta_r\leq2<\frac94$ for every $r\in[2,\infty]$,
	\eqref{sharp-low}, \eqref{sharp-vh} and \eqref{sharp-nh} prove
	\eqref{sharp-upper}.
\end{proof}

Finally, we show that the rates in Lemma~\ref{lem:sharp-upper} are
optimal. Under condition \eqref{2thg-1}, the linearized solution satisfies the lower bounds \eqref{Lstb2}.
\eqref{wave-shell-remainder-final}, these bounds pass to the solution.

\begin{lemma}\label{pL9}
	Assume the hypotheses of Theorem~\ref{th2} and \eqref{2thg-1}. Then,
	for every $2\leq r\leq\infty$, there exists $T_r\geq T$ such that
	\begin{equation}\label{L9-r-lower}
		\min\left\{
		\|n(t)\|_{L^r},
		\|\mathbf v(t)\|_{L^r}
		\right\}
		\geq
		\frac{c_r}{2C_{r,\phi}}(1+t)^{-\beta_r},
		\qquad t\geq T_r,
	\end{equation}
	where $T$ and $c_r$ are the constants in \eqref{Lstb2} $(r=2)$ and
	\eqref{Lstb2} $(r>2)$, and $C_{r,\phi}$ is the norm of $P_l$ on $L^r$.
\end{lemma}

\begin{proof}
	Let $(\bar n^l,\bar{\mathbf v}^{\,l})^T:=P_le^{tB}U_0$. Since
	$\beta_2=\frac34$, \eqref{Lstb2} gives
	\[
	\min\left\{
	\|\bar n^l(t)\|_{L^r},
	\|\bar{\mathbf v}^{\,l}(t)\|_{L^r}
	\right\}
	\geq c_r(1+t)^{-\beta_r},
	\qquad t\geq T .
	\]
	Since $U^l=P_le^{tB}U_0+R$, the triangle inequality and
	\eqref{wave-shell-remainder-final} imply
	\[
	\min\left\{
	\|n^l(t)\|_{L^r},
	\|\mathbf v^l(t)\|_{L^r}
	\right\}
	\geq
	c_r(1+t)^{-\beta_r}
	-C_r(N_0)(1+t)^{-\beta_r-\frac14},
	\qquad t\geq T .
	\]
	Choose $T_r\geq T$ such that
	$C_r(N_0)(1+t)^{-\frac14}\leq\frac{c_r}{2}$ for $t\geq T_r$. Since the
	smooth low-frequency cutoff defines a bounded Fourier multiplier on
	$L^r$, including $r=\infty$, we have
	$\|P_lf\|_{L^r}\leq C_{r,\phi}\|f\|_{L^r}$. Applying this to
	$f\in\{n(t),\mathbf v(t)\}$ proves \eqref{L9-r-lower}.
\end{proof}
The same argument applies to first derivatives to show that the nonlinear part of
$\Lambda U^l$ decays like $(1+t)^{-\frac32}$, faster than the linear rate $(1+t)^{-\frac54}$, so the
first-order rate in Lemma~\ref{pL7} is optimal. We show this detail in the  following Lemma~\ref{pL3}.

\begin{lemma}\label{pL10}
	Assume the hypotheses of Theorem~\ref{th2} and \eqref{2thg-1}. Then
	there exist constants $T'\geq1$ and $c'>0$ such that
	\begin{equation}\label{L10-low-gradient-lower}
		\min\left\{
		\|\nabla u(t)\|_{L^2},
		\|\nabla\mathbf v^l(t)\|_{L^2}
		\right\}
		\geq c'(1+t)^{-\frac54},
		\qquad t\geq T'.
	\end{equation}
\end{lemma}
\begin{proof}
	Let $\eta>0$ be the radius in \eqref{2thg-1}, and fix
	$0<\eta_1\leq\min\{\eta,q_0\}$. Then $\phi(\xi)=1$ for
	$|\xi|\leq\eta_1$, and $b'(q)\geq c(q_*)>0$ on $[0,\eta_1]$. By non-degenerate condition
	\eqref{2thg-1}, $|\widehat n_0(\xi)|\geq c_0$ and
	$\widehat{\mathbf v}_0(\xi)=\mathbf 0$ for $|\xi|\leq\eta_1$. Hence, with
	$q=|\xi|\leq\eta_1$, the linearized solution
	$(\bar n^l,\bar{\mathbf v}^{\,l})^T=P_le^{tB}U_0$ satisfies
	\begin{equation}\label{L10-linear-formulas}
		\widehat{\bar{\mathbf v}^{\,l}}(\xi,t)
		=
		e^{-\frac12q^2t}
		\frac{i\xi}{b(q)}
		\sin(b(q)t)\,\widehat n_0(\xi),
	\end{equation}
	and
	\begin{equation}\label{L10-linear-density}
		\widehat{\bar n^l}(\xi,t)
		=
		e^{-\frac12q^2t}
		\left(
		\cos(b(q)t)
		-\frac{q^2}{2b(q)}\sin(b(q)t)
		\right)
		\widehat n_0(\xi).
	\end{equation}

	First of all, we record an oscillatory estimate. Let $a_t(q):=e^{-q^2t}q^4$. Substituting $y=q\sqrt t$ yields, for $t\geq1$,
\[
c\,t^{-\frac52}
\leq \int_0^{\eta_1} a_t(q)\,dq
= t^{-\frac52}\int_0^{\eta_1\sqrt t}e^{-y^2}y^4\,dy
\leq C\,t^{-\frac52},
\qquad
\int_0^{\eta_1}|a_t'(q)|\,dq\leq C\,t^{-2}.
\]
Since $a_t(0)=0$ and $b'\geq c(q_*)$ on $[0,\eta_1]$, one integration by parts gives
\begin{equation}\label{L10-oscillatory}
\left|\int_0^{\eta_1} a_t(q)\,e^{2itb(q)}\,dq\right|
\leq C\bigl(t^{-1}e^{-\eta_1^2t}+t^{-3}\bigr)
\leq C\,t^{-3},
\qquad t\geq1.
\end{equation}
Because $\sin^2(b(q)t)=\frac12\bigl(1-\cos(2b(q)t)\bigr)$, which is similar for $\cos^2$, combining the lower bound above with \eqref{L10-oscillatory} yields, 
\begin{equation}\label{L10-sin-cos-average}
\int_0^{\eta_1} a_t(q)\sin^2(b(q)t)\,dq\geq c\,t^{-\frac52},
\qquad
\int_0^{\eta_1} a_t(q)\cos^2(b(q)t)\,dq\geq c\,t^{-\frac52},
\end{equation}
for all sufficiently large $t$.

	Next, turn into the velocity component, by \eqref{L10-linear-formulas},
	Plancherel's theorem, polar coordinates and $b(q)\leq\sqrt{u_\infty}\,q$, we obtain
	\[
	\|\Lambda\bar{\mathbf v}^{\,l}(t)\|_{L^2}^2
	\geq
	cc_0^2
	\int_0^{\eta_1}
	e^{-q^2t}
	\frac{q^6}{b(q)^2}
	\sin^2(b(q)t)\,dq
	\geq
	cc_0^2
	\int_0^{\eta_1}
	a_t(q)\sin^2(b(q)t)\,dq .
	\]
	Together with \eqref{L10-sin-cos-average}, this gives
	\begin{equation}\label{L10-linear-velocity-lower-root}
		\|\Lambda\bar{\mathbf v}^{\,l}(t)\|_{L^2}
		\geq c\,t^{-\frac54}.
	\end{equation}

	For the density component, since $\frac{q^2}{2b(q)}\leq Cq$, the
	inequality $(\alpha-\gamma)^2\geq\frac12\alpha^2-\gamma^2$ applied to
	\eqref{L10-linear-density} and \eqref{L10-sin-cos-average} give
	\[
	\|\Lambda\bar n^l(t)\|_{L^2}^2
	\geq
	cc_0^2
	\int_0^{\eta_1}
	a_t(q)\cos^2(b(q)t)\,dq
	-C\int_0^{\eta_1}e^{-q^2t}q^6\,dq
	\geq c\,t^{-\frac52}-Ct^{-\frac72},
	\]
	which implies, for all sufficiently large $t$,
	\begin{equation}\label{L10-linear-density-lower-root}
		\|\Lambda\bar n^l(t)\|_{L^2}
		\geq c\,t^{-\frac54}.
	\end{equation}

	For the nonlinear remainder. Recall that
	$U^l(t)=P_le^{tB}U_0+R(t)$, with $R$ given by \eqref{L9-remainder}. By
	the first-order low-frequency Duhamel estimate in the proof of
	Lemma~\ref{pL3} and \eqref{L3-source-L1},
	\begin{equation}\label{L10-remainder-decay}
		\|\Lambda R(t)\|_{L^2}
		\leq
		C\int_0^t
		(1+t-s)^{-\frac74}
		\|n(s)\mathbf v(s)\|_{L^1}\,ds
		\leq C(N_0)(1+t)^{-\frac32}.
	\end{equation}
	Hence, by \eqref{L10-linear-velocity-lower-root},
	\eqref{L10-linear-density-lower-root} and \eqref{L10-remainder-decay},
	\[
	\begin{aligned}
		\|\Lambda n^l(t)\|_{L^2}
		&\geq
		\|\Lambda\bar n^l(t)\|_{L^2}-\|\Lambda R_n(t)\|_{L^2}
		\geq c(1+t)^{-\frac54}-C(N_0)(1+t)^{-\frac32},\\
		\|\Lambda\mathbf v^l(t)\|_{L^2}
		&\geq
		\|\Lambda\bar{\mathbf v}^{\,l}(t)\|_{L^2}
		-\|\Lambda R_{\mathbf v}(t)\|_{L^2}
		\geq c(1+t)^{-\frac54}-C(N_0)(1+t)^{-\frac32}.
	\end{aligned}
	\]
	Choosing $T'$ sufficiently large, both right-hand sides are bounded
	below by $c'(1+t)^{-\frac54}$ for $t\geq T'$. Finally,
	$\|\Lambda f\|_{L^2}=\|\nabla f\|_{L^2}$ and, since $0\leq\phi\leq1$,
	$\|\nabla n^l\|_{L^2}\leq\|\nabla n\|_{L^2}=\|\nabla u\|_{L^2}$. This
	proves \eqref{L10-low-gradient-lower}.
\end{proof}

\subsection{Proof of Theorem \ref{th2}}\label{subsec:limit}
As in the proof of Lemma~\ref{lem:existence}, we mollify the initial data,
\begin{equation*}
	(n_0^\delta,\mathbf v_0^\delta)
	=(j_\delta*n_0,j_\delta*\mathbf v_0)\in H^3(\mathbb R^3),
	\qquad
	(n_0^\delta,\mathbf v_0^\delta)
	\longrightarrow (n_0,\mathbf v_0)
	\quad\text{in }L^1\cap L^2,
\end{equation*}
and denote by $(n^\delta,\mathbf v^\delta)$ the global classical solution. The a priori estimates in
\cite[Lemmas~5--9]{TangPeng2022} are proved for these smooth solutions, with constants independent of $t$ and $\delta$. Hence, the density bound $\underline{u} < u < \bar{u}$
in \eqref{L1-3} and
$\sup_{t\geq0}\|\mathbf v^\delta(t)\|_{L^{p_0}}\leq3M$
 hold uniformly in $\delta$. With these bounds and equations we have in Lemma \ref{lem:existence}, the upper bounds in 
Lemmas~\ref{pL2}--\ref{lem:sharp-upper} also hold for
$(n^\delta,\mathbf v^\delta)$ uniformly in $\delta$. In particular, there is a constant $C>0$ independent of $t$ and $\delta$ such that
\begin{align}
	&\sup_{\delta>0}\sup_{t\geq0}
	\left(\|n^\delta(t)\|_{L^2}
	+\|\mathbf v^\delta(t)\|_{L^2}
	+\|\mathbf v^\delta(t)\|_{L^4}
	+\|\mathbf v^\delta(t)\|_{L^{p_0}}\right)
	+\sup_{\delta>0}\int_0^\infty\|\nabla n^\delta(t)\|_{L^2}^2\,dt
	\leq C,
	\label{uniform-zero-order}
\end{align}
and $\underline u\leq u_\infty+n^\delta(x,t)\leq\bar u$ for all $ t\geq1,\ x\in\mathbb R^3,\ \delta>0.$ First, 
fix $T>0$ and a ball $K:=B_k\subset\mathbb R^3$. From \eqref{uniform-zero-order},
$n^\delta$ is bounded in $L^\infty(0,T;L^2(K))\cap L^2(0,T;H^1(K))$ and
$\mathbf v^\delta$ is bounded in $L^\infty(0,T;L^2(K))$ uniformly in $\delta$. This together with 
$\partial_t\mathbf v^\delta=\nabla n^\delta$ gives that $\partial_t\mathbf v^\delta$ is bounded in 
$L^2(0,T;L^2(K))$. Moreover, by H\"older's inequality and \eqref{uniform-zero-order}, we have
$$\|n^\delta\mathbf v^\delta\|_{L^{4/3}(K)}
\leq\|n^\delta\|_{L^2(K)}\|\mathbf v^\delta\|_{L^4(K)}\leq C,$$ so that
$\nabla\cdot(n^\delta\mathbf v^\delta)$ is bounded in
$L^\infty(0,T;W^{-1,4/3}(K))$, where $W^{-1,4/3}(K):=(W_0^{1,4}(K))'$. Since
$W^{-1,4/3}(K)\hookrightarrow H^{-2}(K):=(H_0^2(K))'$, it follows that
$\partial_tn^\delta=\Delta n^\delta+u_\infty\nabla\cdot\mathbf v^\delta
+\nabla\cdot(n^\delta\mathbf v^\delta)$ is bounded uniformly in $\delta$ in
$L^2(0,T;H^{-2}(K))$. By the Aubin--Lions--Simon lemma, with
$H^1(K)\Subset L^2(K)\hookrightarrow H^{-2}(K)$ for $n^\delta$ and with
$L^2(K)\Subset H^{-1}(K)\hookrightarrow H^{-2}(K)$ for both $n^\delta$ and
$\mathbf v^\delta$, and a diagonal argument over $T=k$, $K=B_k$,
$k=1,2,\dots$, a subsequence, still denoted by $\delta$, satisfies\rev{, for
every $T>0$ and every ball $K$,}
\begin{align}
	n^\delta&\longrightarrow n
	&&\text{strongly in }L^2((0,T)\times K),
	\label{compact-n}\\
	\mathbf v^\delta&\rightharpoonup\mathbf v
	&&\text{weakly in }L^2((0,T)\times K),
	\label{compact-v}\\
	\nabla n^\delta&\rightharpoonup\nabla n
	&&\text{weakly in }L^2((0,T)\times K),
	\notag\\
	(n^\delta,\mathbf v^\delta)&\longrightarrow(n,\mathbf v)
	&&\text{strongly in }C([0,T];H^{-1}(K)),
	\label{compact-time}
\end{align}
\rev{By \eqref{compact-n} and \eqref{compact-v},
$n^\delta\mathbf v^\delta\to n\mathbf v$ in the sense of distributions, and
hence $(u_\infty+n,\mathbf v)$ is a weak solution of
\eqref{model-1}--\eqref{Boundary}.}

Fix $t\geq0$. By \eqref{uniform-zero-order}, every subsequence of
$n^\delta(t)$ has a further subsequence converging weakly in
$L^2(\mathbb R^3)$, and by \eqref{compact-time} with $T>t$, its limit
coincides with $n(t)$ on every ball $K$. Hence the whole sequence converges,
and the same argument applied to $\mathbf v^\delta(t)$ gives
\begin{equation}\label{pointwise-weak}
	n^\delta(t)\rightharpoonup n(t),
	\qquad
	\mathbf v^\delta(t)\rightharpoonup\mathbf v(t)
	\qquad\text{weakly in }L^2(\mathbb R^3).
\end{equation}
\rev{By \eqref{pointwise-weak} and weak (weak-$*$ if $r=\infty$) lower
semicontinuity, the upper bounds in Theorem~\ref{th2} hold for
$(n,\mathbf v)$}, whereas the
lower bounds are proved for the limit through its low-frequency Duhamel
formula. To this end, we first show that
\begin{equation}\label{product-global}
	\int_0^T\int_{\mathbb R^3}n^\delta\mathbf v^\delta\cdot\varphi\,dx\,dt
	\longrightarrow
	\int_0^T\int_{\mathbb R^3}n\mathbf v\cdot\varphi\,dx\,dt
\end{equation}
for every $\varphi\in L^\infty((0,T)\times\mathbb R^3;\mathbb R^3)$
vanishing outside $(0,T)\times K$. Indeed,
\[
\int_0^T\int_{\mathbb R^3}
\left(n^\delta\mathbf v^\delta-n\mathbf v\right)\cdot\varphi\,dx\,dt
=
\int_0^T\int_{\mathbb R^3}
(n^\delta-n)\mathbf v^\delta\cdot\varphi\,dx\,dt
+
\int_0^T\int_{\mathbb R^3}
n(\mathbf v^\delta-\mathbf v)\cdot\varphi\,dx\,dt .
\]
The first term is bounded by
$\|\varphi\|_{L^\infty}\|n^\delta-n\|_{L^2((0,T)\times K)}
\|\mathbf v^\delta\|_{L^2((0,T)\times K)}$, which tends to zero by
\eqref{compact-n} and \eqref{uniform-zero-order}; the second tends to zero
by \eqref{compact-v}, since $n\varphi\in L^2((0,T)\times K)$. 
Because the low-frequency component satisfies
\begin{equation*}
	P_lU^\delta(t)
	=
	P_le^{tB}U_0^\delta
	+
	\int_0^t
	P_le^{(t-s)B}
	\begin{pmatrix}
		\nabla\cdot(n^\delta\mathbf v^\delta)(s)\\
		\mathbf 0
	\end{pmatrix}
	ds, \qquad \text{for every } \delta>0.
\end{equation*}
For all $\psi\in\mathcal S(\mathbb R^3)$ and fixed $t>0$, we apply \eqref{pointwise-weak},
$\langle P_lU^\delta(t),\psi\rangle\to\langle P_lU(t),\psi\rangle$ and 
$U_0^\delta\to U_0$ in $L^2$ to get \[
\bigl\|P_le^{tB}(U_0^\delta-U_0)\bigr\|_{L^2}
\leq C\|U_0^\delta-U_0\|_{L^2}\longrightarrow0 .
\]
Moving $P_le^{\tau B}$ and
the divergence onto $\psi$, we obtain
\[
\Bigl\langle\int_0^tP_le^{(t-s)B}
\begin{pmatrix}\nabla\cdot n^\delta\mathbf v^\delta(s)\\ \mathbf 0\end{pmatrix}ds,
\psi\Bigr\rangle
=\int_0^t\int_{\mathbb R^3}\Psi(y,t-s)\cdot \cdot n^\delta\mathbf v^\delta(y,s)\,dy\,ds,
\]
where $\Psi(\cdot,\tau):=-\nabla\bigl[(P_le^{\tau B})^*\psi\bigr]_1$and $[\cdot]_1$ denotes the density component. 
\rev{Only the first column of the symbol of $P_le^{\tau B}$ enters $\Psi$; it
is smooth and compactly supported, with derivatives bounded uniformly for
$\tau\in[0,t]$. Hence}
\[
\rev{C_\Psi:=\sup_{\tau\in[0,t]}\sup_{y\in\mathbb R^3}(1+|y|)|\Psi(y,\tau)|<\infty .}
\]
 Given $\varepsilon>0$, let $L:=C_\Psi/\varepsilon$, so that
$|\Psi(y,\tau)|\leq\varepsilon$ for $|y|>L$ and $\tau\in[0,t]$. Then
\[
\left|\int_0^t\int_{\{|y|>L\}}\Psi(y,t-s)\cdot(n^\delta\mathbf v^\delta)(y,s)
\,dy\,ds\right|
\leq\varepsilon\int_0^t\|n^\delta(s)\|\|\mathbf v^\delta(s)\|\,ds
\leq C\varepsilon t.
\]
Since
$\|n(s)\|+\|\mathbf v(s)\|\leq C$ by \eqref{pointwise-weak}, the same bound holds for $(n,\mathbf v)$. On
$\{|y|\leq L\}$, the integral converges by \eqref{product-global} with $t<T$,
$K\supset B_L$ and
$\boldsymbol\zeta(y,s)=\Psi(y,t-s)\mathbf 1_{\{|y|\leq L\}}\mathbf 1_{[0,t]}(s)$.
Because $\varepsilon>0$ is arbitrary, the Duhamel term converge. 
Hence, for every $t\geq0$,
\begin{equation*}
	P_lU(t)
	=
	P_le^{tB}U_0
	+
	\int_0^t
	P_le^{(t-s)B}
	\begin{pmatrix}
		\nabla\cdot(n\mathbf v)(s)\\
		\mathbf 0
	\end{pmatrix}
	ds
\end{equation*}
in $L^2$ sense. \rev{Hence
\eqref{wave-shell-remainder-final} and \eqref{L10-remainder-decay} hold for
the Duhamel term above, and the lower bounds in Theorem~\ref{th2} follow from
\eqref{Lstb2} as in Lemmas~\ref{pL9} and~\ref{pL10}. This completes the proof
of Theorem~\ref{th2}.} 
  
\section{Proof of Proposition \ref{th1}}\label{sec:linear}
\begin{proof}
	\rev{Following the spectral approach used for the linearized
	compressible Navier--Stokes equations (see, e.g., \cite{LiZhang2011,KobayashiShibata2002}),} we first consider the
	linearized homogeneous system of \eqref{rmodel-1}:
	\begin{equation}\label{rmodel-2}
		\begin{cases}
			\partial_t n-\Delta n-u_\infty\nabla\cdot\mathbf v=0,\\
			\partial_t\mathbf v-\nabla n=\mathbf 0,\\
			(n,\mathbf v)(x,0)=(n_0,\mathbf v_0)(x).
		\end{cases}
	\end{equation}
		Writing $\overline U=(\bar n,\bar{\mathbf v})^T$ \rev{for the solution of
	\eqref{rmodel-2}, we have}
	$\partial_t\overline U=B\overline U$, $\overline U(0)=U_0$,
	with
	\begin{equation*}
		B=\begin{pmatrix}\Delta & u_\infty\nabla\cdot\\ \nabla & 0\end{pmatrix},
	\end{equation*}
	so that $\overline U(t)=e^{tB}U_0$. Applying the Fourier transform
	yields $\partial_t\widehat{\overline U}
		=\mathcal{B}(\xi)\widehat{\overline U},
		$ and $
		\widehat{\overline U}(0)=\widehat U_0,$ with
	\begin{equation*}
		\mathcal{B}(\xi)=
		\begin{pmatrix}
			-|\xi|^2 & i u_\infty\xi^T\\
			i\xi & 0_{3\times3}
		\end{pmatrix}.
	\end{equation*}
	For a vector field $\mathbf v$ on $\mathbb R^3$, we use the Helmholtz
	decomposition, see \rev{\cite[\S1.6]{Tsai2018}}. In Fourier variables, the
	projections onto the longitudinal and transverse parts are
	\begin{equation*}
P_\parallel(\xi)=\frac{\xi\otimes\xi}{|\xi|^2},
		\qquad
		P_\perp(\xi)=I_{3\times3}-P_\parallel(\xi),
		\qquad \xi\neq0,
	\end{equation*}
	Then we have $\widehat{\mathbf v}=P_\parallel\widehat{\mathbf v}
	+P_\perp\widehat{\mathbf v}$, and $\partial_t(P_\perp\widehat{\mathbf v})=0$ since $\partial_t\widehat{\mathbf v}=i\xi\widehat n$. In particular, because $\nabla\times\mathbf v_0=\mathbf 0$,
	$P_\perp\widehat{\mathbf v}(t)=P_\perp\widehat{\mathbf v}_0=\mathbf 0$ for
	all $t\geq0$. For notational convenience, we write $q=|\xi|$ and $e=\xi/|\xi|$.  The longitudinal component satisfies
	\begin{equation*}
		\partial_t
		\begin{pmatrix}
			\widehat n\\ e\cdot\widehat{\mathbf v}
		\end{pmatrix}
		=\mathcal B_\parallel(q)
		\begin{pmatrix}
			\widehat n\\ e\cdot\widehat{\mathbf v}
		\end{pmatrix},
		\qquad
		\mathcal B_\parallel(q)=
		\begin{pmatrix}
			-q^2 & i u_\infty q\\
			iq & 0
		\end{pmatrix},
	\end{equation*}
	with characteristic polynomial 
	$\det(\lambda I-\mathcal B_\parallel)=\lambda^2+q^2\lambda+u_\infty q^2$.  This yields the roots for $0<q<2\sqrt{u_\infty}$ that 
	\begin{equation*}
		\lambda_\pm(q)=-\frac{q^2}{2}\pm ib(q),
		\qquad
		b(q)=\sqrt{u_\infty q^2-\frac{q^4}{4}} .
	\end{equation*}
	In particular, for $0<q\leq q_*<\sqrt{2u_\infty}$ as in
	Section~\ref{sec:main},
	\begin{equation*}
		b(q)=\sqrt{u_\infty}\,q+O(q^3),
		\qquad
		\frac{q^2}{b(q)^2}
		=\frac{1}{u_\infty-q^2/4}\asymp1 ,
	\end{equation*}
    where $f\asymp1$ means there are constants
	$0<c\leq C$ independent of $q$, such that $c\leq f\leq C$.
	Including the transverse zero mode, the Fourier multiplier of semigroup $e^{tB}$ is given by
	\begin{equation}\label{green}
		G(\xi,t)=
		\begin{pmatrix}
			E\left(\cos(bt)-\dfrac{q^2}{2b}\sin(bt)\right)
			&
			E\, i u_\infty\dfrac{\sin(bt)}{b}\xi^T
			\\[6pt]
			E\, i\dfrac{\sin(bt)}{b}\xi
			&
			E\left(\cos(bt)+\dfrac{q^2}{2b}\sin(bt)\right)
			P_\parallel(\xi)+P_\perp(\xi)
		\end{pmatrix},
	\end{equation}
    where we denote $ E=e^{-\frac12q^2t}$ and the components of the linearized solution are
	\begin{align}
		\widehat{\bar n}(\xi,t)
		&=
		E\left[
		\left(\cos(bt)-\frac{q^2}{2b}\sin(bt)\right)\widehat n_0(\xi)
		+i u_\infty\frac{\sin(bt)}{b}\,
		\xi\cdot\widehat{\mathbf v}_0(\xi)
		\right],
		\label{n-l-2}\\
		\widehat{\bar{\mathbf v}}(\xi,t)
		&=
		E\left[
		i\xi\frac{\sin(bt)}{b}\widehat n_0(\xi)
		+\left(\cos(bt)+\frac{q^2}{2b}\sin(bt)\right)
		P_\parallel(\xi)\widehat{\mathbf v}_0(\xi)
		\right].
		\label{v-l-2}
	\end{align} 
    Moreover, low-frequency solution $\overline U^{\,l}=P_le^{tB}U_0$ is given by
	$\widehat{\overline U^{\,l}}(\xi,t)=\phi(\xi)G(\xi,t)\widehat U_0(\xi)$.

	For the upper bound $\|\Lambda^k P_l e^{tB}U_0\|_{L^r}
	\leq
	C(1+t)^{-\frac{3}{2}(1-\frac{1}{r})-\frac{k}{2}}
	\|U_0\|_{L^1}$
	showed in \eqref{Lstb1}, due to $U_0\in L^1(\mathbb R^3)$, it holds the bound
	$\sup_\xi|\widehat U_0(\xi)|\leq\|U_0\|_{L^1}$. Since $P_\perp\widehat{\mathbf v}_0=\mathbf 0$, the term $P_\perp(\xi)$
	in \eqref{green} does not contribute. With the boundness of
	$|\xi|/b$ and $q^2/b$ for $0<q<q_*$, a direct computation shows that each of the remaining entries of $G(\xi,t)$ is bounded by $C(u_\infty,q_*)E$, where $C(u_\infty,q_*)>0$ is a
	constant depending only on $u_\infty$ and $q_*$. Consequently,
	\begin{equation*}
		|\widehat{\overline U^{\,l}}(\xi,t)|
		\leq C\phi(\xi)e^{-\frac12q^2t}|\widehat U_0(\xi)|.
	\end{equation*}
	By Plancherel's theorem, for $k>-\frac32$, we have
	\begin{equation*}
		\|\Lambda^k\overline U^{\,l}(t)\|_{L^2}^2
		\leq C\|U_0\|_{L^1}^2
		\int_{|\xi|<q_*}|\xi|^{2k}e^{-|\xi|^2t}\,d\xi
		\leq C(1+t)^{-\frac32-k}\|U_0\|_{L^1}^2,
	\end{equation*}
	and
\begin{equation*}
	\|\Lambda^k\overline U^{\,l}(t)\|_{L^\infty}
	\leq C\|U_0\|_{L^1}
	\int_{|\xi|<q_*}|\xi|^{k}e^{-\frac12|\xi|^2t}\,d\xi
	\leq C(1+t)^{-\frac32-\frac{k}{2}}\|U_0\|_{L^1}.
\end{equation*}
	Interpolating between these $L^2$ and $L^\infty$ estimates yields
	\eqref{Lstb1}.

We now prove the lower bound $\min\left\{
	\|\bar n^l(t)\|_{L^r},
	\|\bar{\mathbf v}^{\,l}(t)\|_{L^r}
	\right\}
	\geq c_r(1+t)^{-\beta_r}$ showed in \eqref{Lstb2}. Under assumption \eqref{2thg-1}, $\phi(\xi)=1$,
	$|\widehat n_0(\xi)|\geq c_0$ and $\widehat{\mathbf v}_0(\xi)=\mathbf0$ on the ball $|\xi|\leq\eta$.
	Hence, it follows from \eqref{v-l-2} that
	\begin{equation*}
		\widehat{\bar{\mathbf v}^{\,l}}(\xi,t)
		=e^{-\frac12q^2t}\,i\xi\,\frac{\sin(b(q)t)}{b(q)}\,
		\widehat n_0(\xi),
		\qquad 0<q\leq\eta .
	\end{equation*}
	Thus, by Plancherel's theorem and polar coordinates, we obtain
	\begin{equation}\label{v-2-2}
	\|\bar{\mathbf v}^{\,l}(t)\|_{L^2}^2
	\geq
	(2\pi)^{-3}\int_{|\xi|\leq\eta_1}
	|\widehat{\bar{\mathbf v}^{\,l}}(\xi,t)|^2\,d\xi
	\geq
	\frac{c_0^2}{2\pi^2}\int_0^{\eta_1} e^{-q^2t}
	\frac{q^2}{b(q)^2}\sin^2(b(q)t)\,q^2\,dq .
\end{equation}
Let $t\geq4/\eta^2$, so that $q=y/\sqrt t\in(0,\eta]$ for $y\in[1,2]$,
and restrict the integral in \eqref{v-2-2} to $1\leq y\leq2$ by substitution
$y=q\sqrt t$. On this interval,
	$t\,b(y/\sqrt t)=\sqrt{u_\infty}\,y\sqrt t+O(t^{-1/2})$ and $2\sqrt t\,b'(y/\sqrt t)\geq c\sqrt t$. Applying
	$\sin^2(t\,b(y/\sqrt t))=\frac12\bigl(1-\cos(2t\,b(y/\sqrt t))\bigr)$ and integrating by parts once, 
    we obtain
	\begin{equation}\label{osc-average}
		\int_1^2e^{-y^2}y^2
		\sin^2\!\left(t\,b(y/\sqrt t)\right)dy
		=
		\frac12\int_1^2e^{-y^2}y^2\,dy+O(t^{-\frac12})
		\geq c>0
	\end{equation}
	for $t$ sufficiently large. Since $q^2/b(q)^2$ admits a positive lower bound on $(0,\eta]$, it follows from \eqref{v-2-2} and \eqref{osc-average} that there exist constants $c>0$ and $T>0$ such that
\begin{equation*}
	\|\bar{\mathbf v}^{\,l}(t)\|_{L^2}^2
	\geq
	\frac{c_0^2}{2\pi^2u_\infty}\,t^{-\frac32}
	\int_1^2e^{-y^2}y^2\sin^2\!\left(t\,b(y/\sqrt t)\right)dy
	\geq c\,(1+t)^{-\frac32},
	\qquad t\geq T .\end{equation*}
	For the density component, applying \eqref{n-l-2} and \eqref{2thg-1} to get 
	\begin{equation*}
		\widehat{\bar n^{\,l}}(\xi,t)
		=e^{-\frac12q^2t}
		\left(\cos(b(q)t)-\frac{q^2}{2b(q)}\sin(b(q)t)\right)
		\widehat n_0(\xi),
		\qquad 0<q\leq\eta .
	\end{equation*}
	Using elementary inequality together with the lower bound $|\widehat n_0(\xi)|\geq c_0$ and the standard estimate $|\widehat n_0(\xi)|\leq\|n_0\|_{L^1}$,
	we obtain
	\begin{equation*}
		\|\bar n^{\,l}(t)\|_{L^2}^2
		\geq
		c\,c_0^2\int_0^\eta e^{-q^2t}\cos^2(b(q)t)\,q^2\,dq
		-C\|n_0\|_{L^1}^2\int_0^\eta e^{-q^2t}q^4\,dq .
	\end{equation*}
	The argument of \eqref{osc-average}, with $\cos^2$ in place of $\sin^2$,
	shows that the first integral is bounded below by $c(1+t)^{-3/2}$, while
	the second one is bounded by $C(1+t)^{-5/2}$. Consequently, after
	increasing $T$, we obtain
	$$\|\bar n^{\,l}(t)\|_{L^2}^2\geq c(1+t)^{-\frac32} \qquad t\geq T. $$

	 Let $f\in\{\bar n^{\,l},
	\bar{\mathbf v}^{\,l}\}$. Since $\nabla\times\mathbf v_0=\mathbf 0$, applying
	Proposition~\ref{lem:wave-shell-kernel} to the kernel $K_0$ of
	$P_le^{tB}$, and \eqref{wave-shell-kernel-Lr} with $r=1$ gives
	$\|K_0(t)\|_{L^1}\leq C(1+t)^{\frac12}$. By Young's convolution inequality, we have
	\begin{equation}\label{linear-L1-growth-corrected}
		\|f(t)\|_{L^1}
		\leq\|K_0(t)\|_{L^1}\|U_0\|_{L^1}
		\leq C(1+t)^{\frac12}\|U_0\|_{L^1}.
	\end{equation}
	Thus the $L^1$ norm of the low-frequency part may grow in time, at most like
$(1+t)^{\frac12}$, whereas the heat semigroup is bounded on $L^1$ uniformly
in $t$. This is an effect of the diffusion wave. Fix $2<r<\infty$ and let
	$\theta_r:=\frac{r-2}{2(r-1)}$, the interpolation inequality $\|f(t)\|_{L^2}\leq\|f(t)\|_{L^1}^{\theta_r}\|f(t)\|_{L^r}^{1-\theta_r}$,
	\eqref{Lstb2} and \eqref{linear-L1-growth-corrected} give
	\begin{equation*}
		\|f(t)\|_{L^r}
		\geq
		\|f(t)\|_{L^2}^{\frac{1}{1-\theta_r}}
		\|f(t)\|_{L^1}^{-\frac{\theta_r}{1-\theta_r}}
		\geq
		c_r(1+t)^{-\frac{3}{4(1-\theta_r)}-\frac{\theta_r}{2(1-\theta_r)}}
		=c_r(1+t)^{-\beta_r},
	\end{equation*}
	 for $t\geq T$. For $r=\infty$, the inequality $\|f(t)\|_{L^2}^2\leq\|f(t)\|_{L^1}\|f(t)\|_{L^\infty}$ gives
	\begin{equation*}
		\|f(t)\|_{L^\infty}
		\geq
		\frac{\|f(t)\|_{L^2}^2}{\|f(t)\|_{L^1}}
		\geq
		c(1+t)^{-2}=c(1+t)^{-\beta_\infty}.
	\end{equation*}
	Combining the estimates for $\bar n^{\,l}$ and $\bar{\mathbf v}^{\,l}$
	proves \eqref{Lstb2}.
\end{proof}

\section{Proof of Proposition \ref{lem:wave-shell-kernel}}\label{sec:wave}
\begin{proof}
	Recall
	\[
	\mathcal K_{\rm div}(\tau)f
	:=
	P_l e^{\tau B}
	\begin{pmatrix}
		\nabla\cdot f\\
		\mathbf 0
	\end{pmatrix}.
	\]
	We use the notation of the proof of Proposition \ref{th1}. Since $0<q\leq q_*<\sqrt{2u_\infty}$, it follows from the definition of
	$b(q)$ that $b'(q)\geq c(q_*)>0$, and \rev{by} the Fourier representation
	\eqref{green}\rev{,} the matrix symbol of
	$\mathcal K_{\rm div}(\tau)$ is \rev{given by}
	\begin{equation}\label{wave-shell-symbol}
		\widehat{\mathcal K_{\rm div}\rev{(\tau)f}}(\xi)
		=
		\phi(\xi)E(q,\tau)
		\begin{pmatrix}
			i\xi^T
			\left(\cos(b(q)\tau)
			-\dfrac{q^2}{2b(q)}\sin(b(q)\tau)\right)\\[6pt]
			-\dfrac{\sin(b(q)\tau)}{b(q)}
			\,\xi\otimes\xi
		\end{pmatrix}
		\widehat f(\xi).
	\end{equation}
	\rev{Writing $\cos(b\tau)$ and $\sin(b\tau)$ in terms of
	$e^{\pm ib\tau}$, we see that the entries of the symbol in
	\eqref{wave-shell-symbol} are}, for $j,k=1,2,3$,
	\begin{equation*}
		\begin{aligned}
			\widehat{\mathcal K_{\rm div}}_{0j}(\xi,\tau)
			&=\xi_j\,\phi(\xi)e^{-\frac12q^2\tau}
			\sum_{\nu=\pm1}e^{i\nu b(q)\tau}m_{\nu,0}(q),
			&\quad
			m_{\nu,0}(q)&:=\frac i2-\frac{\nu}{4}\,\frac{q^2}{b(q)},\\
			\widehat{\mathcal K_{\rm div}}_{kj}(\xi,\tau)
			&=\frac{\xi_k\xi_j}{q}\,\phi(\xi)e^{-\frac12q^2\tau}
			\sum_{\nu=\pm1}e^{i\nu b(q)\tau}m_{\nu,1}(q),
			&\quad
			m_{\nu,1}(q)&:=\frac{i\nu}{2}\,\frac{q}{b(q)},
		\end{aligned}
	\end{equation*}
	where the index $0$ refers to the density and $k$ to the $k$-th velocity
	component. Since $b(q)=q\sqrt{u_\infty-q^2/4}$, the functions $m_{\nu,0}$
	and $m_{\nu,1}$ are smooth on $[-q_*,q_*]$.
	Hence $\widehat{\mathcal K_{\rm div}}_{0j}=\xi_j\hat g_0$ and
	$\widehat{\mathcal K_{\rm div}}_{kj}=\xi_k\xi_j\hat g_1$, where
	\begin{equation}\label{profile-phases}
		\hat g_0:=\phi E\sum_{\nu=\pm1}e^{i\nu b(q)\tau}m_{\nu,0}(q),
		\qquad
		q\,\hat g_1:=\phi E\sum_{\nu=\pm1}e^{i\nu b(q)\tau}m_{\nu,1}(q).
	\end{equation}
	Since $b$ is odd in $q$,
	$\hat g_0,\hat g_1$ are smooth even functions of $q\in\mathbb R$\rev{, and
	their inverse Fourier transforms $g_0,g_1$ are radial. Let} $\rho=|x|$ and
	$g_\gamma(x)=F_\gamma(\rho)$ with $\gamma=0,1$\rev{. Then}
	\[
	K_{{\rm div},0j}=-i\,\partial_jg_0,
	\qquad
	K_{{\rm div},kj}=-\partial_k\partial_jg_1 .
	\]
	\rev{Since} $\partial_jg\rev{_\gamma}=F\rev{_\gamma}'\frac{x_j}{\rho}$ and $\partial_k\partial_jg\rev{_\gamma}=F\rev{_\gamma}''\frac{x_kx_j}{\rho^2}
	+\frac{F\rev{_\gamma}'}{\rho}\bigl(\delta_{kj}-\frac{x_kx_j}{\rho^2}\bigr)$, \rev{we have}
	\begin{equation}\label{K-by-profiles}
		|K_{\rm div}(x,\tau)|
		\leq C\Bigl(|F_0'(\rho)|+|F_1''(\rho)|+\frac{|F_1'(\rho)|}{\rho}\Bigr).
	\end{equation}

	Using the formula for the Fourier transform of the surface measure on $\mathbb S^2$, see \cite[Chapter~IV, Theorem~3.3]{stein1971introduction},
	\[
	\int_{\mathbb S^2}e^{iq\rho\,\omega\cdot\frac{x}{\rho}}\,d\omega
	=4\pi\frac{\sin(q\rho)}{q\rho},
	\]
	and the evenness of $\hat g_\gamma$, we obtain
	\begin{equation}\label{radial-inversion}
		F_\gamma(\rho)
		=\frac{1}{2\pi^2\rho}\int_0^\infty q\,\hat g_\gamma(q)\sin(q\rho)\,dq
		=\frac{H_\gamma(\rho)}{4\pi^2i\,\rho},
		\qquad
		H_\gamma(\rho):=\int_{\mathbb R}q\,\hat g_\gamma(q)\,e^{iq\rho}\,dq .
	\end{equation}
	The function $H_\gamma$ is smooth and odd. By \eqref{profile-phases}, every
	derivative $H_\gamma^{(\ell)}$, $\ell\geq0$, is a sum over $\nu=\pm1$ of
	integrals of the form
	\begin{equation*}
		I_\nu(\rho,\tau)
		=\int_{\mathbb R}e^{i\Phi_\nu(q;\rho,\tau)}\,q^{s}a_\nu(q)\,E\,dq,
		\qquad
		\Phi_\nu(q;\rho,\tau):=\nu\tau b(q)+\rho q,
	\end{equation*}
	where $s=\ell+1$, $a_\nu=i^\ell\phi\,m_{\nu,0}$ for $\gamma=0$, and
	$s=\ell$, $a_\nu=i^\ell\phi\,m_{\nu,1}$ for $\gamma=1$.

	\rev{Let $\tau\geq1$. For every integer $k\geq0$,
	\begin{equation}\label{amplitude-bound}
		|\partial_q^k(q^sa_\nu E)|
		\leq C_k\tau^{\frac{k-s}{2}}e^{-\frac14\tau q^2},
	\end{equation}
	and in particular $|I_\nu|\leq C\tau^{-\frac{s+1}2}$. Moreover,
	$\partial_q\Phi_\nu=\nu\tau b'(q)+\rho$ and
	$\partial_q^k\Phi_\nu=\nu\tau b^{(k)}(q)$ for $k\geq2$. Let $\psi$ be a
	smooth function supported in $[-q_*,q_*]$ that satisfies the bounds
	\eqref{amplitude-bound}. If
	$|\partial_q\Phi_\nu|\geq\lambda\geq\frac12\sqrt\tau$ on the support of
	$\psi$, then $N$ integrations by parts give
	\begin{equation}\label{IBP-principle}
		\Bigl|\int_{\mathbb R}e^{i\Phi_\nu}\psi\,dq\Bigr|
		\leq C_N\Bigl(\frac{\sqrt\tau}{\lambda}\Bigr)^N\tau^{-\frac{s+1}2}.
	\end{equation}}

	Write $c_\infty=\sqrt{u_\infty}$\rev{. There} is
	a constant $C_b>0$ such that
	\[
	|b'(q)-c_\infty|\leq C_bq^2,\qquad |q|\leq q_*.
	\]
	Since a stationary point of $\Phi_\nu$ can occur only for $\nu=-1$, at
	$\rho=\tau b'(q)$, we first consider $c(q_*)\tau/2\leq\rho\leq2c_\infty\tau$ with $\nu=-1$. We call
	\[
	\Bigl\{x\in\mathbb R^3:\ \frac{c(q_*)}{2}\tau\leq|x|\leq2c_\infty\tau\Bigr\}
	\]
	the wave shell. If
	$|\rho-c_\infty\tau|\leq\sqrt\tau$, the bound $|I_{-1}|\leq C\tau^{-\frac{s+1}2}$
	suffices. If $|\rho-c_\infty\tau|\geq\sqrt\tau$, define
	\[
	q_{\mathfrak d}
	:=\min\Bigl\{q_*,\Bigl(\frac{|\rho-c_\infty\tau|}{16 C_b\tau}\Bigr)^{1/2}\Bigr\}.
	\]
	For $|q|\leq\rev{\min\{2q_{\mathfrak d},q_*\}}$, we have
	$\tau|b'(q)-c_\infty|\leq4C_b\tau q_{\mathfrak d}^2\leq|\rho-c_\infty\tau|/4$, hence
	\begin{equation*}
		|\partial_q\Phi_{-1}(q;\rho,\tau)|
		=\bigl|\rho-c_\infty\tau-\tau\bigl(b'(q)-c_\infty\bigr)\bigr|
		\geq\frac34|\rho-c_\infty\tau|\rev{.}
	\end{equation*}
	We now choose an even \rev{cutoff} function $\chi\in C_c^\infty(\mathbb R)$ with $\chi=1$ on $[-1,1]$
	and $\chi=0$ outside $[-2,2]$, and write $I_{-1}=I^{(0)}+I^{(1)}$, where
	$I^{(0)}$ contains the factor $\chi(q/q_{\mathfrak d})$. \rev{Since}
	$|\rho-c_\infty\tau|\geq\sqrt\tau$, we have \rev{$q_{\mathfrak d}\geq c\tau^{-1/4}$ and}
	$|\partial_q^k\chi(q/q_{\mathfrak d})|\leq C_kq_{\mathfrak d}^{-k}
	\leq C_k\tau^{k/2}$\rev{, so that
	$\psi=\chi(q/q_{\mathfrak d})\,q^sa_{-1}E$ satisfies
	\eqref{amplitude-bound}. Taking}
	$\lambda=\frac34|\rho-c_\infty\tau|$ \rev{in} \eqref{IBP-principle} gives
	\begin{equation}\label{IBP-low-frequency}
		|I^{(0)}|
		\leq C_N\tau^{-\frac{s+1}2}
		\Bigl(1+\frac{|\rho-c_\infty\tau|}{\sqrt\tau}\Bigr)^{-N}.
	\end{equation}
	\rev{The integrand of $I^{(1)}$ vanishes for $|q|\leq q_{\mathfrak d}$, and
	$E\leq e^{-\frac14\tau q_{\mathfrak d}^2}e^{-\frac14\tau q^2}$ for
	$|q|\geq q_{\mathfrak d}$. Since
	$|\rho-c_\infty\tau|\leq2c_\infty\tau$ gives
	$\tau q_{\mathfrak d}^2\geq c|\rho-c_\infty\tau|$, we have}
	\begin{equation*}
		\begin{aligned}
			|I^{(1)}|
			&=\Bigl|\int_{\mathbb R}e^{i\Phi_{-1}}\bigl(1-\chi(q/q_{\mathfrak d})\bigr)q^sa_{-1}E\,dq\Bigr|\\
			&\leq C\tau^{-\frac{s+1}2}e^{-c|\rho-c_\infty\tau|}
			\leq C_N\tau^{-\frac{s+1}2}
			\Bigl(1+\frac{|\rho-c_\infty\tau|}{\sqrt\tau}\Bigr)^{-N}.
		\end{aligned}
	\end{equation*}
	Here we used the inequality $e^{-cz}\leq C_N(1+z)^{-N}$ \rev{for $z\geq0$ and}
	$\tau\geq 1$.

	Next, we consider the \rev{remaining cases}: if $\nu=+1$, then $\partial_q\Phi_{+1}\geq c(q_*)\tau+\rho$; if
	$\nu=-1$ and $\rho\leq c(q_*)\tau/2$, then
	$|\partial_q\Phi_{-1}|\geq c(q_*)\tau/2$; if $\nu=-1$ and
	$\rho\geq2c_\infty\tau$, then $\partial_q\Phi_{-1}\geq\rho/2$\rev{, since
	$b'\leq c_\infty$. Thus $|\partial_q\Phi_\nu|\geq\lambda:=c_1(\tau+\rho)$ in
	each case, with some $c_1>0$. Fix $\tau_0\geq\max\{1,2/c(q_*)\}$ such that
	$c_1\tau\geq\sqrt\tau$ for $\tau\geq\tau_0$. Applying \eqref{IBP-principle}
	with $\psi=q^sa_\nu E$ and $2N$ in place of $N$, we get}
	\begin{equation}\label{IBP-inner-region}
		|I_\nu(\rho,\tau)|\leq C_N(\tau+\rho)^{-N}\rev{,
		\qquad \tau\geq\tau_0.}
	\end{equation}
	Let $\tau\geq\rev{\tau_0}$, so that $\rho\geq1$ on the wave shell. By
	\eqref{radial-inversion},
	\[
	F_\gamma'=\frac{1}{4\pi^2i}\Bigl(\frac{H_\gamma'}{\rho}-\frac{H_\gamma}{\rho^2}\Bigr),
	\qquad
	F_\gamma''=\frac{1}{4\pi^2i}\Bigl(\frac{H_\gamma''}{\rho}
	-\frac{2H_\gamma'}{\rho^2}+\frac{2H_\gamma}{\rho^3}\Bigr).
	\]
	On the wave shell, \eqref{IBP-low-frequency}--\eqref{IBP-inner-region}
	give $|H_\gamma^{(\ell)}|\leq C_N\tau^{-\frac{s+1}2}
	(1+|\rho-c_\infty\tau|/\sqrt\tau)^{-N}+C_N\tau^{-N}$, and $\rho^{-1}\leq C\tau^{-1}$.
	Taking into account $s=\ell+1$ for $\gamma=0$ and $s=\ell$ for $\gamma=1$,
	we obtain
	\[
	|F_0'|+|F_1''|+\frac{|F_1'|}{\rho}
	\leq C_N\tau^{-\frac52}\Bigl(1+\frac{|\rho-c_\infty\tau|}{\sqrt\tau}\Bigr)^{-N}
	+C_N\tau^{-N}.
	\]
	\rev{Outside} the wave shell, if $\rho\geq1$, \eqref{IBP-inner-region} bounds
	the left-hand side by $C_N(\tau+\rho)^{-N}$. If $\rho\leq1$, we use Hadamard's lemma and the oddness of
	$H_\gamma$ and $F_1'$ to get
	$F_\gamma^{(k)}(\rho)=\frac{1}{4\pi^2i}\int_0^1\theta^k
	H_\gamma^{(k+1)}(\theta\rho)\,d\theta$ and $F_1'(\rho)/\rho=\int_0^1F_1''(\theta\rho)\,d\theta$, respectively. As
	$\theta\rho\leq1\leq c(q_*)\tau/2$, \eqref{IBP-inner-region} gives
	\begin{equation*}
		\rev{|F_0'(\rho)|+|F_1''(\rho)|+\frac{|F_1'(\rho)|}{\rho}}\leq C_N\tau^{-N}.
	\end{equation*}
	For $0\leq\tau\leq\rev{\tau_0}$, the symbol \rev{in}
	\eqref{wave-shell-symbol} is smooth \rev{in $\xi$ and} supported in $\{q\leq q_*\}$\rev{, with
	derivatives bounded uniformly in $\tau$, so that}
	$|K_{\rm div}(x,\tau)|\leq C_N(1+|x|)^{-N}$. Combining these bounds with
	\eqref{K-by-profiles}, we obtain, for $\tau\geq1$ and every $N$,
	\begin{equation*}
		|K_{\rm div}(x,\tau)|
		\leq
		C_N\tau^{-\frac52}
		\left(
		1+
		\frac{\left||x|-c_\infty\tau\right|}
		{\sqrt{\tau}}
		\right)^{-N}
		+
		C_N(\tau+|x|)^{\rev{-N}}.
	\end{equation*}

	\rev{For $K_0$, since $P_\parallel\widehat{\mathbf v}_0=\widehat{\mathbf v}_0$
	and $P_\perp\widehat{\mathbf v}_0=\mathbf 0$ when
	$\nabla\times\mathbf v_0=\mathbf 0$, \eqref{green} shows that we may take}
	\[
	K_0(\cdot,\tau)=
	\begin{pmatrix}-i\,g_0& -u_\infty\nabla^Tg_1\\
	-\nabla g_1& g_2\,I\end{pmatrix},
	\qquad
	\hat g_2
	\rev{:}=\phi E\sum_{\nu=\pm1}e^{i\nu b\tau}\Bigl(\frac12-\frac{i\nu}{4}\frac{q^2}{b}\Bigr).
	\]
	Thus $|K_0(x,\tau)|\leq C(|F_0|+|F_1'|+|F_2|)$\rev{, where
	$g_2(x)=F_2(\rho)$ and $F_2$ is estimated in the same way as $F_0$}. The entries of $K_0$ involve one
	spatial derivative fewer than those of $K_{\rm div}$, and the same
	argument gives, for $\tau\geq1$,
	\[
	|K_0(x,\tau)|\leq C_N\tau^{-2}
	\Bigl(1+\frac{\left||x|-c_\infty\tau\right|}{\sqrt\tau}\Bigr)^{-N}
	+C_N(\tau+|x|)^{-N}.
	\]
	\rev{This proves \eqref{wave-shell-kernel-pointwise}.}

	We now estimate the $L^r$ norm. For \rev{$1\leq r<\infty$ and} $Nr>3$, the shell term satisfies
	\[
	\int_{\mathbb R^3}
	\Bigl(1+\frac{\left||x|-c_\infty\tau\right|}{\sqrt{\tau}}\Bigr)^{-Nr}dx
	\leq
	C\int_0^\infty
	\rho^2
	\Bigl(1+\frac{|\rho-c_\infty\tau|}{\sqrt{\tau}}\Bigr)^{-Nr}d\rho
	\leq C\tau^{\frac52},
	\]
	and $\|(\tau+|x|)^{-N}\|_{L^r}\leq C_r\tau^{-N+\frac3r}$. Therefore, \rev{taking $N=4$,} for
	$\tau\geq1$ and $1\leq r\leq\infty$, we have
	\[
	\|K_{\rm div}(\tau)\|_{L^r}
	\leq
	C_r\tau^{-\frac52(1-\frac1r)},
	\qquad
	\|K_0(\tau)\|_{L^r}\leq C_r\tau^{-2+\frac{5}{2r}}=C_r\tau^{-\beta_r}.
	\]
	For $0\leq\tau\leq1$, both bounds follow directly from the smooth
	compact Fourier cutoff\rev{. This proves \eqref{wave-shell-kernel-Lr}.} Young's inequality then gives, for every $1\leq p\leq r\leq\infty$,
	\[
	\|\mathcal K_{\rm div}(\tau)f\|_{L^r}
	\leq
	C(1+\tau)^{-\frac52(\frac1p-\frac1r)}
	\|f\|_{L^p}.
	\]
\end{proof}

\bigbreak \noindent \textbf{Acknowledgement}. The authors would like to thank
Associate Professor Houzhi Tang and Associate Professor Zhengmao Chen for
their valuable suggestions. H. Peng was supported by the National Natural
Science Foundation of China under grant 12271112 and the Basic and Applied
Basic Research Project of Guangzhou under grant SL2023A04J01554.

\addcontentsline{toc}{section}{References}
\bibliographystyle{abbrv}   
\bibliography{references}

@article{Adler1966,
  author  = {Adler, J.},
  title   = {Chemotaxis in bacteria},
  journal = {Science},
  volume  = {153},
  pages   = {708--716},
  year    = {1966}
}

@article{KellerSegel1970,
  author  = {Keller, E. F. and Segel, L. A.},
  title   = {Initiation of slime mold aggregation viewed as an instability},
  journal = {J. Theoret. Biol.},
  volume  = {26},
  pages   = {399--415},
  year    = {1970}
}

@article{KellerSegel1971Model,
  author  = {Keller, E. F. and Segel, L. A.},
  title   = {Model for chemotaxis},
  journal = {J. Theoret. Biol.},
  volume  = {30},
  pages   = {225--234},
  year    = {1971}
}

@article{KellerSegel1971Traveling,
  author  = {Keller, E. F. and Segel, L. A.},
  title   = {Traveling bands of chemotactic bacteria: a theoretical analysis},
  journal = {J. Theoret. Biol.},
  volume  = {30},
  pages   = {235--248},
  year    = {1971}
}

@article{LevineSleeman1997,
  author  = {Levine, H. A. and Sleeman, B. D.},
  title   = {A system of reaction diffusion equations arising in the theory of
             reinforced random walks},
  journal = {SIAM J. Appl. Math.},
  volume  = {57},
  pages   = {683--730},
  year    = {1997}
}

@article{LevineSleemanNilsenHamilton2000,
  author  = {Levine, H. A. and Sleeman, B. D. and Nilsen-Hamilton, M.},
  title   = {A mathematical model for the roles of pericytes and macrophages in
             the initiation of angiogenesis. {I}. {T}he role of protease
             inhibitors in preventing angiogenesis},
  journal = {Math. Biosci.},
  volume  = {168},
  pages   = {77--115},
  year    = {2000}
}

@book{Murray2002,
  author    = {Murray, J. D.},
  title     = {Mathematical Biology {I}: An Introduction},
  edition   = {3rd},
  publisher = {Springer-Verlag},
  address   = {New York},
  year      = {2002}
}

@article{HouLiuWangWang2018,
  author  = {Hou, Q. Q. and Liu, C. J. and Wang, Y. G. and Wang, Z. A.},
  title   = {Stability of boundary layers for a viscous hyperbolic system arising
             from chemotaxis: one-dimensional case},
  journal = {SIAM J. Math. Anal.},
  volume  = {50},
  pages   = {3058--3091},
  year    = {2018}
}

@article{HouWang2019,
  author  = {Hou, Q. and Wang, Z.},
  title   = {Convergence of boundary layers for the {K}eller--{S}egel system with
             singular sensitivity in the half-plane},
  journal = {J. Math. Pures Appl. (9)},
  volume  = {130},
  pages   = {251--287},
  year    = {2019}
}

@article{JinLiWang2013,
  author  = {Jin, H. Y. and Li, J. Y. and Wang, Z. A.},
  title   = {Asymptotic stability of traveling waves of a chemotaxis model with
             singular sensitivity},
  journal = {J. Differential Equations},
  volume  = {255},
  pages   = {193--219},
  year    = {2013}
}

@article{JinZou2023,
  author  = {Jin, H. and Zou, F.},
  title   = {Nonlinear stability of traveling waves to a parabolic-hyperbolic
             system modeling chemotaxis with periodic perturbations},
  journal = {J. Differential Equations},
  volume  = {352},
  pages   = {23--66},
  year    = {2023}
}

@article{LiPanZhao2012,
  author  = {Li, T. and Pan, R. H. and Zhao, K.},
  title   = {Global dynamics of a hyperbolic-parabolic model arising from
             chemotaxis},
  journal = {SIAM J. Appl. Math.},
  volume  = {72},
  number  = {1},
  pages   = {417--443},
  year    = {2012},
  doi     = {10.1137/110829453}
}

@article{LiPanZhao2015,
  author  = {Li, D. and Pan, R. H. and Zhao, K.},
  title   = {Quantitative decay of a one-dimensional hybrid chemotaxis model with
             large data},
  journal = {Nonlinearity},
  volume  = {28},
  pages   = {2181--2210},
  year    = {2015},
  doi     = {10.1088/0951-7715/28/7/2181}
}

@article{LiWangZhang2013,
  author  = {Li, J. Y. and Wang, L. N. and Zhang, K. J.},
  title   = {Asymptotic stability of a composite wave of two traveling waves to a
             hyperbolic-parabolic system modeling chemotaxis},
  journal = {Math. Methods Appl. Sci.},
  volume  = {36},
  pages   = {1862--1877},
  year    = {2013}
}

@article{LiWang2009,
  author  = {Li, T. and Wang, Z. A.},
  title   = {Nonlinear stability of traveling waves to a hyperbolic-parabolic
             system modeling chemotaxis},
  journal = {SIAM J. Appl. Math.},
  volume  = {70},
  number  = {5},
  pages   = {1522--1541},
  year    = {2009},
  doi     = {10.1137/09075161X}
}

@article{LiWang2010,
  author  = {Li, T. and Wang, Z. A.},
  title   = {Nonlinear stability of large amplitude viscous shock waves of a
             generalized hyperbolic-parabolic system arising in chemotaxis},
  journal = {Math. Models Methods Appl. Sci.},
  volume  = {20},
  number  = {11},
  pages   = {1967--1998},
  year    = {2010},
  doi     = {10.1142/S0218202510004830}
}

@article{LiZhao2015,
  author  = {Li, H. C. and Zhao, K.},
  title   = {Initial-boundary value problems for a system of hyperbolic balance
             laws arising from chemotaxis},
  journal = {J. Differential Equations},
  volume  = {258},
  number  = {2},
  pages   = {302--338},
  year    = {2015}
}

@article{MartinezWangZhao2018,
  author  = {Martinez, V. and Wang, Z. A. and Zhao, K.},
  title   = {Asymptotic and viscous stability of large-amplitude solutions of a
             hyperbolic system arising from biology},
  journal = {Indiana Univ. Math. J.},
  volume  = {67},
  pages   = {1383--1424},
  year    = {2018}
}

@article{MeiPengWang2015,
  author  = {Mei, M. and Peng, H. Y. and Wang, Z. A.},
  title   = {Asymptotic profile of a parabolic-hyperbolic system with boundary
             effect arising from tumor angiogenesis},
  journal = {J. Differential Equations},
  volume  = {259},
  pages   = {5168--5191},
  year    = {2015}
}

@article{PengWang2018,
  author  = {Peng, H. and Wang, Z.},
  title   = {Nonlinear stability of strong traveling waves for the singular
             {K}eller--{S}egel system with large perturbations},
  journal = {J. Differential Equations},
  volume  = {265},
  pages   = {2577--2613},
  year    = {2018}
}

@article{PengWangZhaoZhu2018,
  author  = {Peng, H. and Wang, Z. and Zhao, K. and Zhu, C.},
  title   = {Boundary layers and stabilization of the singular {K}eller--{S}egel
             system},
  journal = {Kinet. Relat. Models},
  volume  = {11},
  pages   = {1085--1123},
  year    = {2018}
}

@article{PengWang2020,
  author  = {Peng, H. Y. and Wang, Z. A.},
  title   = {On a parabolic-hyperbolic chemotaxis system with discontinuous data:
             well-posedness, stability and regularity},
  journal = {J. Differential Equations},
  volume  = {268},
  pages   = {4374--4415},
  year    = {2020}
}

@article{Wang2013,
  author  = {Wang, Z. A.},
  title   = {Mathematics of traveling waves in chemotaxis},
  journal = {Discrete Contin. Dyn. Syst. Ser. B},
  volume  = {18},
  pages   = {601--641},
  year    = {2013}
}

@article{WangHillen2008,
  author  = {Wang, Z. A. and Hillen, T.},
  title   = {Shock formation in a chemotaxis model},
  journal = {Math. Methods Appl. Sci.},
  volume  = {31},
  pages   = {45--70},
  year    = {2008}
}

@article{ZhangZhu2007,
  author  = {Zhang, M. and Zhu, C. J.},
  title   = {Global existence of solutions to a hyperbolic-parabolic system},
  journal = {Proc. Amer. Math. Soc.},
  volume  = {135},
  pages   = {1017--1027},
  year    = {2007}
}

@article{ZhangDengSun2013,
  author  = {Zhang, Y. H. and Deng, H. Y. and Sun, M. B.},
  title   = {Global analysis of smooth solutions to a hyperbolic-parabolic coupled
             system},
  journal = {Front. Math. China},
  volume  = {8},
  pages   = {1437--1460},
  year    = {2013}
}

@article{ZhangTanLaiSun2012,
  author  = {Zhang, Y. H. and Tan, Z. and Lai, B. S. and Sun, M. B.},
  title   = {Global analysis of smooth solutions to a generalized
             hyperbolic-parabolic system modeling chemotaxis},
  journal = {Chinese Ann. Math. Ser. A},
  volume  = {33},
  pages   = {27--38},
  year    = {2012}
}

@article{ZhangTanSun2013NARWA,
  author  = {Zhang, Y. H. and Tan, Z. and Sun, M. B.},
  title   = {Global existence and asymptotic behavior of smooth solutions to a
             coupled hyperbolic-parabolic system},
  journal = {Nonlinear Anal. Real World Appl.},
  volume  = {14},
  pages   = {465--482},
  year    = {2013}
}

@article{ZhangTanSun2013CAM,
  author  = {Zhang, Y. H. and Tan, Z. and Sun, M. B.},
  title   = {Global smooth solutions to a coupled hyperbolic-parabolic system},
  journal = {Chinese Ann. Math. Ser. A},
  volume  = {34},
  pages   = {29--46},
  year    = {2013}
}

@article{GuoXiaoZhaoZhu2009,
  author  = {Guo, J. and Xiao, J. X. and Zhao, H. J. and Zhu, C. J.},
  title   = {Global solutions to a hyperbolic-parabolic coupled system with large
             initial data},
  journal = {Acta Math. Sci. Ser. B Engl. Ed.},
  volume  = {29},
  number  = {3},
  pages   = {629--641},
  year    = {2009}
}

@article{DengLi2014,
  author  = {Deng, C. and Li, T.},
  title   = {Well-posedness of a {3D} parabolic-hyperbolic {K}eller--{S}egel
             system in the {S}obolev space framework},
  journal = {J. Differential Equations},
  volume  = {257},
  pages   = {1311--1332},
  year    = {2014}
}

@article{FanZhao2012,
  author  = {Fan, J. and Zhao, K.},
  title   = {Blow up criterion for a hyperbolic-parabolic system arising from
             chemotaxis},
  journal = {J. Math. Anal. Appl.},
  volume  = {394},
  pages   = {687--695},
  year    = {2012}
}

@article{GuanWangLvXu2016,
  author  = {Guan, X. Y. and Wang, S. L. and Lv, Y. and Xu, F. Y.},
  title   = {The optimal convergence rates for the multi-dimensional chemotaxis
             model in critical {B}esov spaces},
  journal = {Acta Appl. Math.},
  volume  = {143},
  pages   = {91--104},
  year    = {2016}
}

@article{Hao2012,
  author  = {Hao, C.},
  title   = {Global well-posedness for a multidimensional chemotaxis model in
             critical {B}esov spaces},
  journal = {Z. Angew. Math. Phys.},
  volume  = {63},
  pages   = {825--834},
  year    = {2012}
}

@article{LiLiZhao2011,
  author  = {Li, D. and Li, T. and Zhao, K.},
  title   = {On a hyperbolic-parabolic system modeling chemotaxis},
  journal = {Math. Models Methods Appl. Sci.},
  volume  = {21},
  number  = {8},
  pages   = {1631--1650},
  year    = {2011},
  doi     = {10.1142/S0218202511005519}
}

@article{PengWenZhu2014,
  author  = {Peng, H. Y. and Wen, H. Y. and Zhu, C. J.},
  title   = {Global well-posedness and zero diffusion limit of classical solutions
             to the {3D} conservation laws arising in chemotaxis},
  journal = {Z. Angew. Math. Phys.},
  volume  = {65},
  pages   = {1167--1188},
  year    = {2014}
}

@article{PengWangZhu2022,
  author  = {Peng, H. Y. and Wang, Z. A. and Zhu, C. J.},
  title   = {Global weak solutions and asymptotics of a singular {PDE}-{ODE}
             chemotaxis system with discontinuous data},
  journal = {Sci. China Math.},
  volume  = {65},
  pages   = {269--290},
  year    = {2022}
}

@article{RebholzWangWangZerfasZhao2019,
  author  = {Rebholz, L. G. and Wang, D. and Wang, Z. and Zerfas, C. and
             Zhao, K.},
  title   = {Initial boundary value problems for a system of parabolic
             conservation laws arising from chemotaxis in multi-dimensions},
  journal = {Discrete Contin. Dyn. Syst.},
  volume  = {39},
  pages   = {3789--3838},
  year    = {2019}
}

@article{TangPeng2022,
  author  = {Tang, H. Y. and Peng, H. Y.},
  title   = {Global weak solutions and asymptotics of a {3D} chemotaxis system},
  journal = {J. Guangdong Univ. Technol.},
  volume  = {39},
  pages   = {93--98},
  year    = {2022}
}

@article{WangWangZhao2021,
  author  = {Wang, D. H. and Wang, Z. A. and Zhao, K.},
  title   = {Cauchy problem of a system of parabolic conservation laws arising
             from a {K}eller--{S}egel type chemotaxis model in multi-dimensions},
  journal = {Indiana Univ. Math. J.},
  volume  = {70},
  pages   = {1--47},
  year    = {2021}
}

@article{WangXiangYu2016,
  author  = {Wang, Z. and Xiang, Z. and Yu, P.},
  title   = {Asymptotic dynamics on a singular chemotaxis system modeling onset
             of tumor angiogenesis},
  journal = {J. Differential Equations},
  volume  = {260},
  pages   = {2225--2258},
  year    = {2016}
}

@article{XieZhangXiaoWei2013,
  author  = {Xie, W. J. and Zhang, Y. H. and Xiao, Y. D. and Wei, W.},
  title   = {Global existence and convergence rates for the strong solutions in
             {$H^2$} to the {3D} chemotaxis model},
  journal = {J. Appl. Math.},
  pages   = {Art. ID 391056},
  year    = {2013}
}

@misc{TaoWangYangZhong2025,
  author = {Tao, Q. and Wang, D. and Yang, Y. and Zhong, M.},
  title  = {Asymptotic behavior of solutions to a singular chemotaxis system in
            multi-dimensions},
  note   = {arXiv:2512.02583},
  year   = {2025}
}

@article{HuWu2020,
  author  = {Hu, X. P. and Wu, G. C.},
  title   = {Optimal decay rates of isentropic compressible {N}avier--{S}tokes
             equations with discontinuous initial data},
  journal = {J. Differential Equations},
  volume  = {269},
  pages   = {8132--8172},
  year    = {2020}
}

@article{LiZhang2011,
  author  = {Li, H. L. and Zhang, T.},
  title   = {Large time behavior of isentropic compressible {N}avier--{S}tokes
             system in {$\mathbb{R}^3$}},
  journal = {Math. Methods Appl. Sci.},
  volume  = {34},
  pages   = {670--682},
  year    = {2011}
}

@article{HoffZumbrun1995,
  author  = {Hoff, D. and Zumbrun, K.},
  title   = {Multi-dimensional diffusion waves for the {N}avier--{S}tokes
             equations of compressible flow},
  journal = {Indiana Univ. Math. J.},
  volume  = {44},
  number  = {2},
  pages   = {603--676},
  year    = {1995},
  doi     = {10.1512/iumj.1995.44.2003}
}

@article{HoffZumbrun1997,
  author  = {Hoff, D. and Zumbrun, K.},
  title   = {Pointwise decay estimates for multidimensional {N}avier--{S}tokes
             diffusion waves},
  journal = {Z. Angew. Math. Phys.},
  volume  = {48},
  number  = {4},
  pages   = {597--614},
  year    = {1997},
  doi     = {10.1007/s000330050049}
}

@article{LiuWang1998,
  author  = {Liu, T.-P. and Wang, W.},
  title   = {The pointwise estimates of diffusion wave for the {N}avier--{S}tokes
             systems in odd multi-dimensions},
  journal = {Comm. Math. Phys.},
  volume  = {196},
  number  = {1},
  pages   = {145--173},
  year    = {1998},
  doi     = {10.1007/s002200050418}
}

@article{KobayashiShibata2002,
  author  = {Kobayashi, T. and Shibata, Y.},
  title   = {Remark on the rate of decay of solutions to linearized compressible
             {N}avier--{S}tokes equations},
  journal = {Pacific J. Math.},
  volume  = {207},
  number  = {1},
  pages   = {199--234},
  year    = {2002}
}

@article{ChenPanTong2021,
  author  = {Chen, Y. and Pan, R. and Tong, L.},
  title   = {The sharp time decay rate of the isentropic {N}avier--{S}tokes system
             in {$\mathbb{R}^3$}},
  journal = {Electron. Res. Arch.},
  volume  = {29},
  pages   = {1945--1967},
  year    = {2021},
  doi     = {10.3934/era.2020099}
}

@book{Tsai2018,
  author    = {Tsai, T.-P.},
  title     = {Lectures on {N}avier--{S}tokes Equations},
  series    = {Graduate Studies in Mathematics},
  volume    = {192},
  publisher = {American Mathematical Society},
  address   = {Providence, RI},
  year      = {2018}
}

@book{stein1971introduction,
  title={Introduction to Fourier analysis on Euclidean spaces},
  author={Stein, Elias M and Weiss, Guido},
  volume={1},
  year={1971},
  publisher={Princeton university press}
}

@article{LiWang2025,
  author  = {Li, Shenghan and Wang, Yong},
  title   = {Diffusion wave phenomena and optimal time decay for
             incompressible viscoelastic flows},
  journal = {arXiv:2512.22921},
  year    = {2025}
}

@article{Shibata2000,
  author  = {Shibata, Yoshihiro},
  title   = {On the rate of decay of solutions to linear viscoelastic equation},
  journal = {Math. Methods Appl. Sci.},
  volume  = {23},
  number  = {3},
  pages   = {203--226},
  year    = {2000}
}

@article{Ishigaki2020,
  author  = {Ishigaki, Yusuke},
  title   = {Diffusion wave phenomena and {$L^p$} decay estimates of
             solutions of compressible viscoelastic system},
  journal = {J. Differential Equations},
  volume  = {269},
  number  = {12},
  pages   = {11195--11230},
  year    = {2020}
}

@book{Liu1985,
  author    = {Liu, Tai-Ping},
  title     = {Nonlinear Stability of Shock Waves for Viscous Conservation Laws},
  series    = {Mem. Amer. Math. Soc.},
  volume    = {56},
  number    = {328},
  publisher = {American Mathematical Society},
  address   = {Providence, RI},
  year      = {1985}
}
\end{document}